\UseRawInputEncoding
\documentclass[12pt,a4paper]{article}
\usepackage[T1]{fontenc}
\usepackage{lmodern}
\usepackage[a4paper,margin=1in]{geometry}
\usepackage{amsmath,amssymb,amsthm,mathtools}
\usepackage{microtype,booktabs,array,indentfirst}
\usepackage{graphicx}
\usepackage{xcolor}
\definecolor{ink}{RGB}{24,61,94}
\usepackage[colorlinks=true,linkcolor=blue,citecolor=blue,urlcolor=blue]{hyperref}
\hypersetup{
    pdftitle={Minimizing higher Robin eigenvalues with a volume constraint},
    pdfsubject={Spectral geometry and shape optimization},
    pdfauthor={Guowei Dai, Yijia Long, Yingxin Sun}
}

\allowdisplaybreaks[1]
\numberwithin{equation}{section}
\newtheorem{theorem}{Theorem}[section]
\newtheorem{proposition}[theorem]{Proposition}
\newtheorem{lemma}[theorem]{Lemma}

\title{Minimizing higher Robin eigenvalues with a volume constraint\thanks{Research supported by NNSF of China (No. 12371110).}}
\author{Guowei Dai\thanks{Corresponding author. School of Mathematical Sciences,
Dalian University of Technology, Dalian, 116024, P.R. China.
E-mail: daiguowei@dlut.edu.cn.},\,\,\,
Yijia Long\thanks{School of Mathematical Sciences, Dalian University of Technology,
Dalian 116024, P.R. China.},\,\,\,
Yingxin Sun\thanks{School of Mathematical Sciences, Dalian University of Technology,
Dalian 116024, P.R. China.}}
\date{}

\begin{document}
\maketitle
\vspace{-3em}

\begin{abstract}
Let \(\Omega\) be an open set of finite positive measure in \(\mathbb R^d\),
\(d\ge2\), with locally Lipschitz boundary. Let \(B_r\) be a ball of
volume \(\left|\Omega\right|/n\), where \(n\ge3\). We prove that, for
\(0<\alpha r\le c_d\), the mean of the first \(n\) Robin eigenvalues
of \(\Omega\) is at least the first Robin eigenvalue of \(B_r\).
Thus \(n\) equal balls minimize both the mean and the \(n\)th
eigenvalue. Equality holds precisely for a union of \(n\) equal balls with
pairwise disjoint closures. We give an explicit constant
\(c_d>0\) independent of \(n\). The proof uses the first \(n\)
eigenfunctions to partition \(\Omega\) and estimates the resulting
boundary integrals by averaging.
\end{abstract}

\noindent\textbf{Keywords.} Robin Laplacian; Eigenvalue minimization;
Faber--Krahn inequality; Spectral partition; Shape optimization.

\smallskip
\noindent\textbf{2020 Mathematics Subject Classification.}
35P15; 49Q10; 35J25; 58J50.

\section{Introduction}

Among all homogeneous membranes of prescribed area and tension, fixed
along their boundary, which one has the lowest fundamental frequency?
Rayleigh \cite{Rayleigh} conjectured that it is the circular membrane.
Equivalently, the disk should minimize the first Dirichlet
eigenvalue of the Laplacian among plane domains of given area. Faber \cite{Faber} and Krahn \cite{Krahn} proved
the conjecture, and Krahn \cite{Krahn1926} extended the result to
higher dimensions. If one considers the second eigenvalue instead,
the minimum is attained by the union of two disjoint balls of equal
volume. This is the Krahn--Szeg\H{o} inequality; see
\cite[Theorems~3.2.1 and~4.1.1]{Henrot}.

The same two sets occur in the corresponding problems for the Robin
Laplacian with a positive boundary parameter. It is therefore natural
to ask whether the union of \(n\) equal balls minimizes the \(n\)th
eigenvalue. For \(n\ge3\) the answer depends, in general, on the
boundary parameter. We shall prove that the answer is affirmative
for all small positive values of this parameter, with
a bound depending only on the dimension, the volume and \(n\).

We work in dimension \(d\ge2\) and fix a volume \(c>0\). We consider open sets
\(\Omega\subset\mathbb R^d\) of Lebesgue measure \(\left|\Omega\right|=c\)
with locally Lipschitz boundary. By this we mean that, in a
neighborhood of each boundary point and after a rigid change of
coordinates, \(\Omega\) coincides with the region above the graph
of a Lipschitz function. We call an
open set of positive finite measure satisfying this condition
\emph{admissible}. It need be neither connected nor bounded.

For \(\alpha>0\), let us denote by
\(\lambda_j\left(\Omega,\alpha\right)\) the \(j\)th eigenvalue of
\[
 -\Delta u=\lambda u \quad\text{in }\Omega,\qquad
 \partial_\nu u+\alpha u=0 \quad\text{on }\partial\Omega .
\]
Here \(\Delta\) denotes the Laplacian and \(\partial_\nu u\) the
derivative in the direction of the exterior unit normal \(\nu\).
We number the eigenvalues in nondecreasing order, starting with
\(j=1\) and counting multiplicities. The variational formulation is
given in Section~\ref{sec:form}.

On a fixed bounded Lipschitz open set, setting \(\alpha=0\) gives the
Neumann problem, whereas the Robin eigenvalues tend to the Dirichlet
eigenvalues as \(\alpha\) tends to \(+\infty\) \cite{BFK}. These two
limiting problems behave quite differently under a volume constraint.
Among connected bounded Lipschitz open sets of prescribed volume, the
ball maximizes the first positive Neumann eigenvalue, by the
Szeg\H{o}--Weinberger inequality \cite[Theorem~7.1.1]{Henrot}.
Bucur and Henrot \cite{BucurHenrot} proved that, among bounded
Lipschitz open sets of prescribed volume, the second nontrivial
Neumann eigenvalue is maximized by the union of two disjoint balls of
equal volume, with equality only for such a union. In their notation,
\(0=\mu_0(\Omega)\leq\mu_1(\Omega)\leq\mu_2(\Omega)\leq\cdots\),
so their \(\mu_2\) is our \(\lambda_3(\Omega,0)\). This is a
maximization result, in contrast to the minimization statement below.

The corresponding minimization problem becomes degenerate when
disconnected sets are allowed. The indicator functions of distinct connected components belong to
\(H^1(\Omega)\), have zero gradient in \(\Omega\), and are
linearly independent. They span an \(n\)-dimensional subspace on
which the Neumann quadratic form vanishes. Thus, if a bounded
Lipschitz open set \(\Omega\) has at least \(n\) connected
components, the min--max principle gives
\[
 \lambda_1(\Omega,0)=\cdots=\lambda_n(\Omega,0)=0.
\]
Since the Neumann eigenvalues are nonnegative, every such set
minimizes the \(n\)th Neumann eigenvalue under a volume constraint.
Which of these sets, if any, still minimize the \(n\)th eigenvalue
when \(\alpha\) becomes positive?

For the first Robin eigenvalue the ball is a minimizer for every
\(\alpha>0\). This is the Robin Faber--Krahn inequality, proved by
Bossel \cite{Bossel} in the plane and by Daners \cite{Daners} in
arbitrary dimension. Daners and Kennedy \cite{DK} established the
case of equality. Bucur, Ferone, Nitsch and Trombetti \cite{BFNT}
obtained a quantitative form of the inequality, which we recall in
Section~\ref{sec:form}. For the second eigenvalue, Kennedy
\cite{KennedySecond} proved that two equal balls are optimal for
every \(\alpha>0\).

Let \(B_r\left(x\right)\) denote the open ball of radius \(r\) and
center \(x\), let \(B_r=B_r\left(0\right)\), and let \(\omega_d\)
be the volume of the unit ball in \(\mathbb R^d\). For \(n\ge3\), put
\[
 r=\left(\frac{c}{n\omega_d}\right)^{1/d},\qquad
 \mathcal B_n=\bigcup_{i=1}^n B_r\left(x_i\right),\qquad
 \left|x_i-x_j\right|>2r\quad\left(i\ne j\right).
\]
Each component contributes one copy of its first eigenvalue. Hence
\[
 \lambda_1\left(\mathcal B_n,\alpha\right)=\cdots
 =\lambda_n\left(\mathcal B_n,\alpha\right)=\lambda_1\left(B_r,\alpha\right).
\]

Kennedy \cite[Theorem~3.1(i)]{KennedyHigher} proved that, for every
fixed bounded Lipschitz open set \(\Omega\) of volume \(c\) which is
not a union of \(n\) equal balls, there exists \(\alpha_\Omega>0\)
such that
\[
 \lambda_n\left(\Omega,\alpha\right)>\lambda_n\left(\mathcal B_n,\alpha\right)
 \qquad\text{for }0<\alpha<\alpha_\Omega .
\]
Can one choose the same \(\alpha_\Omega\) for all competitors?
This is the question raised by Bucur, Freitas and Kennedy
\cite[Open Problem~4.38]{BFK}. More precisely, they ask whether
there exists \(\alpha_0>0\), depending only on \(d,n,c\), such that
\[
 \lambda_n\left(\Omega,\alpha\right)\ge
 \lambda_n\left(\mathcal B_n,\alpha\right)
 \qquad\text{for every }0<\alpha<\alpha_0
\]
and every sufficiently smooth open set \(\Omega\) of volume \(c\).

To see why the dependence on \(\Omega\) matters, suppose first that
\(\Omega\) is bounded and connected. The variational principle gives
\[
 \lambda_n\left(\Omega,\alpha\right)
 \ge\lambda_2\left(\Omega,0\right)>0,
 \qquad
 \lim_{\alpha\downarrow0}\lambda_1\left(B_r,\alpha\right)=0 .
\]
This proves the assertion for this particular \(\Omega\). The
difficulty is that even \(\lambda_n\left(\Omega,0\right)\) can be
arbitrarily small among connected open sets of volume \(c\).

Indeed, join \(n\) unit cubes in a row by straight cylinders of
length one and radius \(\epsilon\), and denote the resulting open
set by \(\Omega_\epsilon\). Given \(b_1,\ldots,b_n\in\mathbb R\),
let \(u\) be equal to \(b_i\) on the \(i\)th cube and interpolate
linearly between consecutive values along the axis of each cylinder.
Since the traces agree at the ends of the cylinders, \(u\) and its
first weak derivatives are square integrable, that is,
\(u\in H^1\left(\Omega_\epsilon\right)\). Denoting by \(\omega_{d-1}\)
the volume of the unit ball in \(\mathbb R^{d-1}\), we have
\[
 \int_{\Omega_\epsilon}u^2\,\mathrm{d}x\ge\sum_{i=1}^n b_i^2,\qquad
 \int_{\Omega_\epsilon}\left|\nabla u\right|^2\,\mathrm{d}x
 =\omega_{d-1}\epsilon^{d-1}\sum_{i=1}^{n-1}
                         \left(b_{i+1}-b_i\right)^2 .
\]
The last sum is at most \(4\sum_i b_i^2\). Applying the min--max
principle \cite{Davies} to this space of dimension \(n\), we obtain
\(\lambda_n\left(\Omega_\epsilon,0\right)
\le4\omega_{d-1}\epsilon^{d-1}\).
The same conclusion, namely convergence to zero, holds after
dilation to volume \(c\), since the dilation factors tend to
\(\left(c/n\right)^{1/d}\).

One might try to cut the cylinders and apply the Robin Faber--Krahn
inequality on each of the resulting pieces. Even in this simple
example a difficulty arises. The Robin integral on the boundary
of each piece includes the section along which we have cut the
cylinder. The sum of the local energies therefore contains two
integrals over this section, whereas the energy on
\(\Omega_\epsilon\) contains none. This observation will guide
our choice of a partition for an arbitrary open set.

Antunes, Freitas and Kennedy \cite[Sections~2, 4 and~5]{AFK}
studied the distribution of eigenvalues among the components of a
disconnected minimizer. Their numerical results and comparisons
between unions of balls suggest that, for fixed volume, the relevant
scale for \(\alpha\) is \(n^{1/d}\). Bucur and Giacomini \cite{BG}
proved existence for a relaxed formulation in which both the
functions and their discontinuity sets are allowed to vary.
For finite unions of rectangles in the plane, Freitas and Kennedy
\cite[Theorem~B]{FK} showed that the union of \(n\) equal squares
is optimal for \(\alpha\) up to a constant times \(\sqrt{n/c}\).
In this last problem one can use separation of variables on each
rectangle. For general open sets even the choice of the pieces is
part of the problem.

We minimize the sum of the first \(n\) eigenvalues. Why
consider the sum when we are interested in the last eigenvalue?
On \(\mathcal B_n\) their arithmetic mean is precisely the \(n\)th
eigenvalue, whereas on any other set it cannot exceed the \(n\)th
eigenvalue. A lower bound for the mean, with equality on
\(\mathcal B_n\), will therefore suffice.

By scaling, the parameter to be considered is the product
\(a=\alpha r\); see \eqref{eq:scale}. All logarithms are natural. Set
\[
 V=\min\left\{n,\left(64d\right)^d\right\},\qquad
 H=\max\left\{16,\sqrt{6\log\left(128V\right)}\right\},\qquad
 a_{d,n}=\frac{1}{\left(H+32\right)^2}.
\]

Our main result is as follows.

\begin{theorem}\label{thm:main}
Let \(d\ge2\), \(n\ge3\), and let \(\Omega\) be an admissible open set
of volume \(c\). For \(0<\alpha r\le a_{d,n}\),
\begin{equation}\label{eq:result}
 \lambda_n\left(\Omega,\alpha\right)
 \ \ge\ \frac{1}{n}\sum_{j=1}^n\lambda_j\left(\Omega,\alpha\right)
 \ \ge\ \lambda_1\left(B_r,\alpha\right)
 =\lambda_n\left(\mathcal B_n,\alpha\right).
\end{equation}
Equality in the second inequality holds if and only if \(\Omega\)
is the union of \(n\) balls of radius \(r\) with pairwise disjoint
closures. The same characterization holds for equality between the two extreme
terms in \eqref{eq:result}.
\end{theorem}

Let us point out two consequences of the theorem. First, since
\(V\le\left(64d\right)^d\), the number \(a_{d,n}\) is bounded below,
independently of \(n\), by
\[
 c_d=\left(32+\max\left\{16,
 \sqrt{6\log\left(128\left(64d\right)^d\right)}\right\}\right)^{-2}.
\]
Thus the conclusion holds, in particular, for
\[
 0<\alpha\le c_d\left(\frac{n\omega_d}{c}\right)^{1/d}.
\]
This answers Open Problem~4.38 of \cite{BFK} and gives the scale
suggested in \cite{AFK}. The theorem does not determine the largest
such interval. In particular, it leaves open whether, once
\(\mathcal B_n\) ceases to be optimal, it remains nonoptimal for
all larger parameters, as conjectured in \cite{FK}.

Secondly, we may fix \(c\) and \(\alpha>0\) and let \(n\) tend to
infinity. Since \(\alpha r\) tends to zero, the theorem
shows that \(\mathcal B_n\) minimizes both quantities for all
sufficiently large \(n\). Let \(\Lambda_n\left(c,\alpha\right)\)
denote the infimum of \(\lambda_n\left(\Omega,\alpha\right)\) over
all admissible open sets of volume \(c\) in \(\mathbb R^d\).
For such \(n\), Theorem~\ref{thm:main}, together with
\eqref{eq:scale} and \eqref{eq:elementary}, gives
\[
 d\alpha\left(\frac{n\omega_d}{c}\right)^{1/d}-\alpha^2
 \ \le\ \Lambda_n\left(c,\alpha\right)
 =\frac{\lambda_1\left(B_1,\alpha r\right)}{r^2}
 \ \le\ d\alpha\left(\frac{n\omega_d}{c}\right)^{1/d}.
\]
Thus the upper bound of Antunes, Freitas and Kennedy
\cite[Theorem~2.5]{AFK} gives the exact leading term of the minimum.

The proof begins with an observation about the second eigenvalue,
which is particularly amenable to comparison. On a connected open set a second
eigenfunction changes sign. At least one of the two sets on which
it is positive or negative has volume at most \(c/2\). This is the
starting point of Kennedy's proof \cite{KennedySecond}. Can one
argue in the same way with an \(n\)th eigenfunction? A nodal domain
is a connected component of the set where the eigenfunction does
not vanish. Courant's theorem \cite{CH} gives \emph{at most} \(n\)
nodal domains. To obtain a piece of volume at most \(c/n\) by
counting volumes alone, we would need \emph{at least} \(n\).

Consider instead the first \(n\) eigenfunctions. On \(\mathcal B_n\)
we may take, on each ball, a positive first eigenfunction of unit
\(L^2\) norm and extend it by zero to the other balls. The vector
formed by these functions has a constant direction on each ball,
and the directions corresponding to distinct balls are orthogonal.
This suggests how to look for a partition of \(\Omega\).

Let \(u_1,\ldots,u_n\) be real functions of finite Robin energy,
orthonormal in \(L^2\left(\Omega\right)\). Denote by \(U\) the
column vector with components \(u_j\) and set
\[
 w=\left|U\right|,\qquad \xi=U/w\quad\text{where }w>0,\qquad
 \mathrm{d}\mu=w^2\,\mathrm{d}x .
\]
For any unit vector \(e\in\mathbb R^n\), orthonormality gives
\[
 \int_\Omega\left|\xi\cdot e\right|^2\,\mathrm{d}\mu=1,
 \qquad \mu\left(\Omega\right)=n .
\]
Thus the set on which \(U\) lies on a given line has \(\mu\)-measure
at most one. In particular, it is the mass of such a set, and not
its volume, that is controlled by orthogonality. The use of
normalized eigenfunction vectors to construct partitions occurs
also in the work of Lee, Oveis Gharan and Trevisan \cite{LOT} on
higher order Cheeger inequalities for graphs. Here we identify
opposite directions, since they give the same squared projection.

How can we estimate the Robin integral on the new boundaries?
For smooth functions, wherever \(w>0\), we have
\[
 \sum_{j=1}^n\left|\nabla u_j\right|^2
 =\left|\nabla w\right|^2+w^2\left|\nabla\xi\right|^2 .
\]
The first term, together with the boundary integral of \(w^2\),
allows us to apply the Robin Faber--Krahn inequality on each piece.
We reserve part of the second term to estimate the cost of the
cuts. Indeed, if we cut according to the angle between \(\xi\) and
a fixed line and then vary this angle, the coarea formula
\cite[Chapter~3]{EG} replaces the integral over the cut by a volume
integral involving \(\left|\nabla\xi\right|\) to the first power.
To control it by the square of \(\left|\nabla\xi\right|\) we shall
also need a positive term on the region swept out by the cut.

Two estimates enter the proof. On a piece where the directions are
close to a line, the mass \(m\) may exceed one. By Bessel's
inequality, the projections of the \(u_j\) onto a single normalized
first eigenfunction of the piece have total squared norm at most
one. When \(m>1\), a mass of at least \(m-1\) remains in the orthogonal
complement, where the Rayleigh quotient is bounded below by the
second eigenvalue. We shall need a lower
bound for the sum of the first two eigenvalues. To obtain it we
allow a deficit \(\delta\), defined as a supremum over all pieces
and all volumes. The angular radius is chosen so that \(m\le4/3\).
Consequently the excess mass is at most \(m/4\). For two functions
the total mass is two, and the resulting deficit is at most
\(\delta/2\). Taking the supremum will then give \(\delta=0\).

On the remaining set we have a uniform bound on the mass of
directions close to any given line. We select points where a Gaussian
linear functional of \(\xi\) exceeds a prescribed level. Directions
far apart are seldom selected together. This gives the positive
term needed to estimate the integrals over the cuts. Finally, by
averaging over translates of a ball, we obtain a bound independent
of the number of functions.

The rest of the paper is arranged as follows.
In Section~\ref{sec:form} we set up the Robin quadratic form and
derive the lower bound for the sum of the first two eigenvalues.
Section~\ref{sec:partition} contains the partition
argument: we select directions, estimate the contribution of the
remaining directions, and control the common interfaces.
In Section~\ref{sec:pass} we justify the approximation steps and
extend the form estimate to admissible open sets. The proof of the
main theorem, including the equality characterization, is given
in Section~\ref{sec:end}.

\section{Variational setup and a two-eigenvalue estimate}\label{sec:form}

The usual variational characterization of the Robin eigenvalues
requires a little care here, since an admissible open set need
not be bounded. We first specify the domain of the quadratic form.

Let \(E\) be an admissible open set. We use real functions
and write \(\mathrm{d}\sigma=\mathrm{d}\mathcal H^{d-1}\)
on a Lipschitz boundary, where \(\mathcal H^{d-1}\) denotes Hausdorff
measure of dimension \(d-1\). We write \(L^2\) for the space of
square integrable functions and \(H^1\left(E\right)\) for the functions in \(L^2\left(E\right)\)
whose weak first derivatives also belong to \(L^2\left(E\right)\). The trace
\(\operatorname{Tr}u\) is the boundary value obtained by continuity
from smooth functions on each Lipschitz patch \cite{McLean}. Although the trace is locally square integrable,
the integral of its square over the whole boundary need not be finite. For
\(s>0\) we therefore put
\begin{align}
 \mathcal V\left(E\right)&=\left\{u\in H^1\left(E\right):\operatorname{Tr}u\in L^2\left(\partial E,\mathrm{d}\sigma\right)\right\},
 \label{eq:domain}\\
 q_{E,s}\left[u\right]&=\int_E\left|\nabla u\right|^2\,\mathrm{d}x
      +s\int_{\partial E}\left|\operatorname{Tr}u\right|^2\,\mathrm{d}\sigma .
 \label{eq:form}
\end{align}
Let \(q_{E,s}\left(u,v\right)\) denote the associated symmetric
bilinear form. An eigenfunction corresponding to \(\lambda\) is a nonzero \(u\in\mathcal V\left(E\right)\) satisfying
\[
 q_{E,s}\left(u,v\right)=\lambda\int_E uv\,\mathrm{d}x
 \quad\text{for every }v\in\mathcal V\left(E\right).
\]
Write \(\left\|u\right\|_2\) for the \(L^2\) norm. The form norm is \(\left(q_{E,s}\left[u\right]+\left\|u\right\|_2^2\right)^{1/2}\).
When \(E\) is bounded, the trace theorem gives
\(\mathcal V\left(E\right)=H^1\left(E\right)\). In the general case
we shall use the following density result.

\begin{lemma}\label{lem:compact}
The restrictions to \(E\) of functions in
\(C_c^\infty\left(\mathbb R^d\right)\), the space of smooth functions
of compact support, are dense in \(\mathcal V\left(E\right)\) in the
form norm. A nonnegative function admits such approximants that
are nonnegative on all of \(\mathbb R^d\).
\end{lemma}
\begin{proof}
Let \(u\in\mathcal V\left(E\right)\). Choose a smooth function
\(\chi_R\) with values in \(\left[0,1\right]\), equal to one on \(B_R\),
supported in \(B_{2R}\) and such that \(\left|\nabla\chi_R\right|\le C/R\),
where \(C\) is independent of \(R\). The error in the gradient tends to zero since
\[
 \left\|\nabla\left(u-\chi_Ru\right)\right\|_2
 \le \left\|\nabla u\right\|_{L^2\left(E\setminus B_R\right)}+\left(C/R\right)\left\|u\right\|_2 .
\]
Moreover, \(\chi_Ru\to u\) in \(L^2\left(E\right)\) and the traces
converge in \(L^2\left(\partial E\right)\) by dominated convergence.
It remains to approximate \(\chi_Ru\) for a fixed \(R\).
By a partition of unity and the extension theorem for Lipschitz
sets \cite{McLean}, we may extend \(\chi_Ru\) to a function of
compact support in \(H^1\left(\mathbb R^d\right)\). If \(u\ge0\),
we replace this extension by its positive part. We then regularize
by convolution with a nonnegative mollifier. Since the supports
are contained in a fixed compact set, continuity of the trace on
finitely many boundary patches gives convergence in the form norm.
\end{proof}

The form \eqref{eq:form} is densely defined, since its domain
contains \(C_c^\infty\left(E\right)\). It is also closed. Indeed,
a Cauchy sequence for the form norm converges in \(H^1\left(E\right)\)
and its traces converge in \(L^2\left(\partial E,\mathrm{d}\sigma\right)\).
On each bounded boundary patch the latter limit is the trace of
the former. By Lemma~\ref{lem:compact}, the same form is obtained
by closure from the continuous \(H^1\) functions of compact support
in \(\overline E\). As \(E\) has finite measure and \(s>0\), the
associated heat semigroup is compact at every positive time
\cite[Corollary~5.2]{AW}. The spectrum therefore consists of a
sequence of eigenvalues of finite multiplicity tending to
\(+\infty\) \cite{Davies}.

In particular, the min--max principle \cite{Davies} expresses the eigenvalues
in terms of the Rayleigh quotient, the form divided by the squared
\(L^2\) norm:
\[
 \lambda_j\left(E,s\right)=
 \min_{\substack{V\subset\mathcal V\left(E\right)\\\dim V=j}}
 \ \max_{0\ne u\in V}\frac{q_{E,s}\left[u\right]}{\left\|u\right\|_{L^2\left(E\right)}^2}.
\]

We shall also need the case of equality in the first eigenvalue
comparison. Let \(B\) be a ball of the same volume as \(E\).
The Fraenkel asymmetry of \(E\) is defined by
\[
 \mathcal A\left(E\right)
 =\inf_{y\in\mathbb R^d}\frac{\left|E\triangle\left(y+B\right)\right|}{\left|E\right|},
\]
where \(\triangle\) denotes symmetric difference. The quantitative Robin
Faber--Krahn inequality asserts that there exists a constant
\(C=C\left(d,s,\left|E\right|\right)>0\) such that
\begin{equation}\label{eq:quantform}
 \lambda_1\left(E,s\right)\ge\lambda_1\left(B,s\right)+C\mathcal A\left(E\right)^2 .
\end{equation}
For bounded Lipschitz open sets we refer to
\cite[Theorem~1.1]{BFNT}. Let us explain how to deduce
\eqref{eq:quantform} for the form \eqref{eq:form} on an arbitrary
admissible open set. Fix \(u\in C_c^\infty\left(\mathbb R^d\right)\)
with \(\int_E u^2\,\mathrm{d}x>0\). The geometric approximation of
Lemma~\ref{lem:approx} below, which is independent of any spectral
estimate, gives bounded smooth sets \(E_j\) of volume \(\left|E\right|\)
on which the integrals of \(u^2,\left|\nabla u\right|^2\) and the
boundary integral of \(u^2\) converge to those on \(E\). Also
\[
 \left|\mathcal A\left(E_j\right)-\mathcal A\left(E\right)\right|
 \le \frac{\left|E_j\triangle E\right|}{\left|E\right|}.
\]
Since the volumes are equal, the constant in \eqref{eq:quantform}
is independent of \(j\). For all sufficiently large \(j\) the
restriction of \(u\) to \(E_j\) is nonzero. Applying the inequality
to its Rayleigh quotient and letting \(j\) tend to infinity, we
obtain the same bound for the quotient on \(E\). It remains to take
the infimum over \(u\) and use Lemma~\ref{lem:compact}.

If \(\lambda_1\left(E,s\right)=\lambda_1\left(B,s\right)\), then \(\mathcal A\left(E\right)=0\).
The centers of balls approaching the infimum cannot escape to infinity:
their intersections with the finite volume set \(E\) would tend to
zero in measure. Translation continuity in \(L^1\) therefore gives
a ball agreeing with \(E\) almost everywhere. They agree as open
sets, since at each boundary point the local graph condition gives
positive exterior volume in every small neighborhood.

The Robin parameter changes with the length scale under dilation.
The scaling identity \cite[Section~2]{AFK} is
\begin{equation}\label{eq:scale}
 \lambda_j\left(tE,s\right)=t^{-2}\lambda_j\left(E,ts\right)\qquad \left(t>0\right).
\end{equation}
Indeed, under \(x\mapsto tx\), the squared volume norm, the
Dirichlet integral and the squared boundary norm are multiplied
by \(t^d,t^{d-2}\) and \(t^{d-1}\), respectively. The same change of
variables preserves the trace integrability in \eqref{eq:domain}
also when \(E\) is unbounded.

From now on we fix \(d,n\) as in Theorem~\ref{thm:main}, keep \(V,H\) fixed
at their values in the introduction and set
\begin{equation}\label{eq:normal}
 0<a=\alpha r\le a_{d,n},\qquad
 h\left(s\right)=\lambda_1\left(B_1,s\right),\qquad
 v\left(E\right)=\left|E\right|/\omega_d .
\end{equation}
By \eqref{eq:scale} the desired comparison reduces to a set of
normalized volume \(n\) with parameter \(a\). We also need to work
with pairs of functions on sets of arbitrary volume. To keep the
two applications distinct we use \(N\) for the number of functions:
\[
 \text{either }\ N=2,\quad T=v\left(\Omega\right)/2>0,
 \qquad\text{or }\ N=n,\quad T=v\left(\Omega\right)/n=1 .
\]
The parameter \(a\) is the same in both cases. In particular we do
not rescale it when passing to a smaller set.

For a family of functions, write \(U=\left(u_1,\ldots,u_N\right)^{\mathsf T}\), where
\(u_j\in\mathcal V\left(\Omega\right)\) and \({}^{\mathsf T}\)
denotes transposition. For the fixed parameter \(a\), set
\[
 Q_\Omega\left(U\right)=\sum_{j=1}^N q_{\Omega,a}\left[u_j\right],\qquad
 w=\left|U\right|,\qquad \xi=U/w\quad\text{on }\left\{w>0\right\}.
\]
We use the same notation on every open subset on which these forms
are defined. Let \(I_N\) be the identity matrix of order \(N\). Wherever
\(w>0\), the matrix \(I_N-\xi\xi^{\mathsf T}\) is the orthogonal
projection onto the hyperplane normal to \(\xi\). This observation
allows us to define the energy due to the variation of the direction
without differentiating \(U/w\) at a zero of \(U\). We put
\begin{equation}\label{eq:A}
 A_\Omega\left(U\right)=\int_{\left\{w>0\right\}}\sum_{k=1}^d
    \left|\left(I_N-\xi\xi^{\mathsf T}\right)\partial_kU\right|^2\,\mathrm{d}x .
\end{equation}
We take the integrand to be zero on \(\left\{w=0\right\}\). In particular,
\(0\le A_\Omega\left(U\right)\le\int_\Omega\left|\nabla U\right|^2\,\mathrm{d}x\), where the
matrix norm is the Euclidean norm of all entries. If \(U\) is smooth
and \(w>0\), differentiation of \(U=w\xi\) gives
\[
 \partial_kU=\xi\partial_kw+w\partial_k\xi,\qquad
 \xi\cdot\partial_k\xi=0,\qquad
 \left(I_N-\xi\xi^{\mathsf T}\right)\partial_kU=w\partial_k\xi.
\]
It follows that
\begin{equation}\label{eq:split}
 \left|\nabla U\right|^2=\left|\nabla w\right|^2+w^2\left|\nabla\xi\right|^2,\qquad
 A_\Omega\left(U\right)=\int_\Omega w^2\left|\nabla\xi\right|^2\,\mathrm{d}x .
\end{equation}

If the components are orthonormal in \(L^2\left(\Omega\right)\), then with
\(\mathrm{d}\mu=w^2\,\mathrm{d}x\) we have
\begin{equation}\label{eq:iso}
 \int_\Omega \xi\xi^{\mathsf T}\,\mathrm{d}\mu=I_N,\qquad
 \mu\left(\Omega\right)=N,\qquad
 \int_\Omega \left|\xi\cdot e\right|^2\,\mathrm{d}\mu=1
 \quad\left(\left|e\right|=1\right).
\end{equation}
The last two relations follow by taking the trace and testing the
matrix identity against \(e\), respectively. The definition of \(\mu\)
makes the choice of \(\xi\) on the zero set irrelevant.

\subsection{A lower bound for the sum of two eigenvalues}\label{sec:ball}

The partition to be constructed below will consist of sets of
different volumes. We first look for a lower bound for the first
eigenvalue of a ball which is exact at the unit ball and for which
halving the volume always adds the same quantity. This is the reason
for using the logarithm of the volume.

For \(s>0\), testing with a constant gives \(h\left(s\right)\le ds\).
For the reverse estimate, first take \(z\) smooth on
\(\overline{B_1}\). Since the exterior unit normal on the unit sphere
is \(x\), the divergence theorem applied to the vector field
\(xz^2\) gives
\[
 \int_{\partial B_1}z^2\,\mathrm{d}\sigma
 =\int_{B_1}\operatorname{div}(xz^2)\,\mathrm{d}x
 =d\int_{B_1}z^2\,\mathrm{d}x
  +2\int_{B_1}z\,x\cdot\nabla z\,\mathrm{d}x .
\]
Expanding the square and using this identity, we obtain
\[
\begin{aligned}
 q_{B_1,s}\left[z\right]
 &=\int_{B_1}\left|\nabla z\right|^2\,\mathrm{d}x
   +s\int_{\partial B_1}z^2\,\mathrm{d}\sigma\\
 &=\int_{B_1}\left|\nabla z+sxz\right|^2\,\mathrm{d}x
   +\int_{B_1}\left(ds-s^2\left|x\right|^2\right)z^2\,\mathrm{d}x .
\end{aligned}
\]
Density of smooth functions in \(H^1(B_1)\) \cite{McLean}
extends the identity to every \(z\in H^1(B_1)\).
Dropping the nonnegative square and using \(\left|x\right|\le1\) yields
\begin{equation}\label{eq:elementary}
 d\,s-s^2\le h\left(s\right)\le d\,s.
\end{equation}
It follows also from the variational characterization that \(h\)
is nondecreasing and concave, being the infimum of a family of
nondecreasing affine functions of \(s\). In particular, \(h\) is
continuous on \(\left(0,\infty\right)\) and extends continuously to
zero with \(h\left(0\right)=0\).

By Bucur, Ferone, Nitsch and Trombetti \cite[Lemma~2.1]{BFNT},
the function
\[
 G\left(t\right)=t\lambda_1\left(B_t,a\right)=h\left(at\right)/t,\qquad t>0,
\]
is convex. It is nonincreasing by concavity of \(h\) and
\(h\left(0\right)=0\). Let \(\ell\le0\) be its right derivative at \(1\).
Thus \(G\left(t\right)\ge h\left(a\right)+\ell\left(t-1\right)\).
Divide by \(t\) and use \(1/t\ge1-\log t\), noting that
\(h\left(a\right)-\ell>0\):
\[
 \lambda_1\left(B_t,a\right)
 \ge\ell+\frac{h\left(a\right)-\ell}{t}
 \ge h\left(a\right)-\left(h\left(a\right)-\ell\right)\log t .
\]
Define
\[
 K=\frac{h\left(a\right)-\ell}{ad},\qquad
 L\left(v\right)=h\left(a\right)-aK\log v\quad\left(v>0\right).
\]
Since \(H\ge16\), we have \(a\le1/48^2\), and \eqref{eq:elementary} gives
\(K\ge h\left(a\right)/\left(ad\right)\ge1-a/d\ge63/64\).
Putting \(t=v^{1/d}\) and applying \eqref{eq:quantform}, we obtain
\begin{equation}\label{eq:twobounds}
 \lambda_1\left(E,a\right)\ge\lambda_1\left(B_{v^{1/d}},a\right)
 \ge L\left(v\right),\qquad
 L\left(v/2\right)=L\left(v\right)+aK\log 2,
 \qquad v=v\left(E\right).
\end{equation}

For a bounded Lipschitz open set \(E\) of normalized volume
\(v\), we seek a lower bound for the sum of its first two eigenvalues,
with target \(2L\left(v/2\right)\). It is instructive to see what
one obtains by estimating them separately. The Robin Faber--Krahn
inequality and Kennedy's inequality for the second eigenvalue
\cite{KennedySecond}, followed by \eqref{eq:twobounds}, give the
lower bound
\(L\left(v\right)+L\left(v/2\right)=2L\left(v\right)+aK\log2\).
We obtain only half the increase required when passing from \(v\)
to \(v/2\).

Let us measure the largest possible error in the desired inequality.
For a real number \(x\), write \(x_+=\max\left\{x,0\right\}\).
With \(d,a\) fixed, let
\begin{equation}\label{eq:delta}
 \delta=\sup_E\left[2L\left(v\left(E\right)/2\right)
 -\lambda_1\left(E,a\right)-\lambda_2\left(E,a\right)\right]_+ ,
\end{equation}
where \(E\) ranges over all nonempty bounded Lipschitz open sets in
\(\mathbb R^d\), with no restriction on volume or connectedness.
Since both eigenvalues are bounded below by
\(L\left(v\left(E\right)\right)\), we have \(0\le\delta\le2aK\log2\).
It follows from the definition of \(\delta\) that
\begin{equation}\label{eq:pair}
 \lambda_1\left(E,a\right)+\lambda_2\left(E,a\right)
 \ge 2L\left(v\left(E\right)\right)+2aK\log2-\delta
\end{equation}
for every such \(E\). We do not yet know that \(\delta=0\).
We shall use \eqref{eq:pair} on the pieces of a partition to
prove the following proposition.

\begin{proposition}\label{prop:form}
Let \(\Omega\) be admissible, with \(N,T,a\) as in
Section~\ref{sec:form}. Suppose that the components of
\(U\in\mathcal V\left(\Omega\right)^N\) are orthonormal in
\(L^2\left(\Omega\right)\) and that \(u_1\ge0\) almost everywhere.
Then
\begin{equation}\label{eq:strong}
 Q_\Omega\left(U\right)-NL\left(T\right)
 \ge \gamma A_\Omega\left(U\right)-\frac{N}{4}\delta,\qquad
 \gamma=\frac18\left[1-\frac{\left(H+31\right)^2}{\left(H+32\right)^2}\right]>0 .
\end{equation}
\end{proposition}

Before proving the proposition, let us see how it implies the
inequality in Theorem~\ref{thm:main}. On each open set \(E\) in
\eqref{eq:delta}, choose a nonnegative normalized first
eigenfunction. This is possible since taking the absolute value
preserves the Rayleigh quotient. Minimizing the quotient on its
orthogonal complement gives a second eigenfunction, which we also
normalize. Applying \eqref{eq:strong} with \(N=2\) and
\(T=v\left(E\right)/2\), and omitting the nonnegative term
\(\gamma A_E\left(U\right)\), we get
\[
 2L\left(v\left(E\right)/2\right)-\lambda_1\left(E,a\right)
       -\lambda_2\left(E,a\right)\le\delta/2 .
\]
Notice that \(a\) and \(\delta\) are the same for every \(E\), although
\(T\) varies. Taking positive parts and then the supremum over \(E\),
we obtain \(\delta\le\delta/2\), whence \(\delta=0\). No assumption
that the supremum is attained is needed. Taking now \(N=n\) and
\(T=1\) in \eqref{eq:strong} gives the desired lower bound
\(nh\left(a\right)\) for the sum. We shall use the term
\(\gamma A_\Omega\left(U\right)\) to discuss equality.

We turn to the proof of Proposition~\ref{prop:form}.
In Sections~\ref{sec:core}--\ref{sec:assembly} we assume that
\(\Omega\) is bounded with smooth boundary, that \(U\) is smooth in a
neighborhood of \(\overline\Omega\), that \(w>0\) on
\(\overline\Omega\), and that \eqref{eq:iso} holds. These restrictions
on the regularity and on \(w\) will be removed in Section~\ref{sec:pass}.
The signs of the
individual functions play no role at this stage. Write
\(z=\left|\nabla\xi\right|\). For a measurable piece \(E\subset\Omega\)
set
\[
 m_E=\mu\left(E\right),\qquad s_E=v\left(E\right)/T,\qquad
 A_E=\int_E z^2\,\mathrm{d}\mu .
\]
The distinction between \(m_E\) and \(s_E\) will be useful.
The former is the mass \(\int_E\left|U\right|^2\,\mathrm{d}x\), the
latter the volume of \(E\) divided by the mean volume
\(\left|\Omega\right|/N\). They agree on \(\Omega\) but may differ
on a subset. For a Lipschitz piece put
\begin{equation}\label{eq:excess}
 \mathcal R\left(E\right)=Q_E\left(U\right)-m_E L\left(T\right)
                        -aK\left(m_E-s_E\right).
\end{equation}
In this definition \(Q_E\) uses the restrictions of all the functions and the
Robin integral on the \emph{whole} boundary of \(E\). We assign
zero to the empty piece. Since \(m_\Omega=s_\Omega=N\), the left
side of \eqref{eq:strong} is \(\mathcal R\left(\Omega\right)\).
The sum of the corrections \(-aK\left(m_E-s_E\right)\) over a
partition is zero. We shall see below how this particular choice
allows us to pass from an estimate in terms of volume to one in
terms of mass. For a finite partition into Lipschitz open sets
\(E_i\), up to a set of measure zero, we have
\begin{equation}\label{eq:interface}
 \mathcal R\left(\Omega\right)=\sum_i\mathcal R\left(E_i\right)
 -2a\int_{\Sigma}w^2\,\mathrm{d}\sigma ,
\end{equation}
where \(\Sigma\) is the union of the interior faces counted once.
Here we assume that, up to sets of zero surface measure, an
interior face lies on the boundaries of exactly two pieces, while
a point of \(\partial\Omega\) lies on the boundary of exactly one.
Since the two traces agree on each interior face, the corresponding
boundary integral occurs twice in the sum. This proves
\eqref{eq:interface}.

On a nonempty piece write \(m=m_E\), \(s=s_E\) and \(v=v\left(E\right)\).
By \eqref{eq:split} and \eqref{eq:twobounds},
\[
 Q_E\left(U\right)=q_{E,a}\left[w\right]+A_E
 \ge mL\left(v\right)+A_E .
\]
Since \(L\left(v\right)=L\left(T\right)-aK\log s\), it follows that
\begin{equation}\label{eq:scalar}
 \mathcal R\left(E\right)\ge A_E-aK\left(m\log s+m-s\right).
\end{equation}
Since \(m\log\left(s/m\right)\le s-m\), we may replace the expression
in parentheses by \(m\log m\) to obtain the weaker bound
\(\mathcal R\left(E\right)\ge A_E-aKm\log m\). This will suffice
in Section~\ref{sec:core}. In Section~\ref{sec:far} it is essential
to keep \(s\) in \eqref{eq:scalar} until after averaging.

\section{The partition estimate}\label{sec:partition}

\subsection{Directions concentrated near a line}\label{sec:core}

If the values of \(U\) on a set \(E\) belong to a fixed line,
\eqref{eq:iso} gives \(m_E\le1\), and the last estimate of
Section~\ref{sec:ball} gives \(\mathcal R\left(E\right)\ge A_E\).
What happens if the directions are merely close to a line?
The mass may now exceed one. We shall see that the contribution
of the second eigenvalue compensates for the loss due to the term
\(-m_E\log m_E\).

For any measurable subset \(E\) of \(\Omega\), consider the matrix
\[
 M\left(E\right)=\int_E\xi\xi^{\mathsf T}\,\mathrm{d}\mu .
\]
By \eqref{eq:iso}, \(0\le M\left(E\right)\le I_N\) in the order of
quadratic forms.

Since the projections onto \(e\) and \(-e\) have the same square,
we identify each unit vector with its opposite. For unit vectors
\(e,e'\) and a positive angle \(\tau\), we put
\[
 \theta\left(e,e'\right)=\arccos\left|e\cdot e'\right|,\qquad
 C\left(e,\tau\right)=\left\{x\in\Omega:\theta\left(\xi\left(x\right),e\right)<\tau\right\}.
\]
Thus \(\theta\) is the smaller of the spherical distances from
\(e\) to \(e'\) and to \(-e'\). It is a distance on the space of
lines through the origin: the triangle inequality follows from
that on the sphere by choosing the signs of the two end vectors
relative to the middle one.

We wish to select directions \(e_i\) in such a way that the sets
\(C\left(e_i,\tau\right)\) remain disjoint as \(\tau\) varies in
an interval. This freedom in the choice of \(\tau\) will be used
in Section~\ref{sec:assembly}. Fix
\[
 \rho=\frac{\pi}{12},\qquad R=\frac{\pi}{6},\qquad b=\frac23,\qquad
 k\left(u\right)=\left(1-\frac{1-u^2}{\sin^2\rho}\right)_+
 \quad\left(0\le u\le1\right).
\]
The function \(k\left(\left|\xi\cdot e\right|\right)\) is positive
precisely on \(C\left(e,\rho\right)\). Its particular dependence
on the squared projection will allow us to enlarge the angle from
\(\rho\) to \(R\).

For a measurable remainder \(D'\subset\Omega\), maximize
\[
 \int_{D'} k\left(\left|\xi\cdot e\right|\right)\,\mathrm{d}\mu
 =\int_{D'}\left(1-\frac{1-\left|\xi\cdot e\right|^2}{\sin^2\rho}\right)_+
                      \,\mathrm{d}\mu
\]
over unit vectors \(e\). A maximizer exists by continuity under the
integral and compactness. Start with \(D'=\Omega\). If the maximum
is greater than \(b\), record a maximizing direction \(e_i\), remove
\(F_i=D'\cap C\left(e_i,\rho\right)\) and repeat on \(D'\setminus F_i\).
As \(0\le k\le1\), each removal uses mass at least \(b\); there are
at most \(N/b\) centers.

Let us verify that \(e_i\) is an eigenvector of \(M\left(F_i\right)\)
corresponding to its largest eigenvalue. Indeed, on \(F_i\) the
positive part in the definition of \(k\) can be omitted at \(e_i\),
and the integrand vanishes on the rest of \(D'\) at this step.
If the integral of \(\left|\xi\cdot e\right|^2\) over the \emph{fixed}
set \(F_i\) were larger for some other \(e\), so would be the
integral of the affine expression inside the positive part.
Taking its positive part and integrating over \(D'\) could only
increase the latter integral, contrary to the choice of \(e_i\).
The assertion follows from the variational characterization of
the largest eigenvalue \cite{HJ}. Denote this eigenvalue by
\(\lambda_i^*\). Since \(k\left(u\right)\le u^2\), we have
\(\lambda_i^*>b\).

For \(i\ne j\), disjointness of \(F_i,F_j\) and \eqref{eq:iso} give
\[
 I_N\ge M\left(F_i\right)+M\left(F_j\right)\ge b\left(e_i e_i^{\mathsf T}+e_j e_j^{\mathsf T}\right).
\]
The largest eigenvalue on the right is \(b\left(1+\left|e_i\cdot e_j\right|\right)\), as
seen by taking the sum and difference of the two unit vectors.
Both \(\lambda_i^*,\lambda_j^*\) exceed \(b\), so the matrix inequality
remains valid when \(b\) is replaced by their minimum. Thus \(b\left(1+\left|e_i\cdot e_j\right|\right)<1\). Consequently
\[
 \left|e_i\cdot e_j\right|< 1/b-1=2\cos^2R-1=\cos\left(2R\right).
\]
Thus the centers have mutual distance greater than \(2R\).
The regions \(C\left(e_i,R\right)\) are disjoint, and no earlier removal can
have met \(C\left(e_i,\rho\right)\). In particular \(F_i=C\left(e_i,\rho\right)\).
Write \(t\left(x\right)=\min_i\theta\left(\xi\left(x\right),e_i\right)\), with \(t=\pi/2\) if
there are no centers. Every measurable \(D\subset\left\{t>\rho\right\}\)
lies in the last remainder, so the stopping rule gives
\begin{equation}\label{eq:capbound}
 \int_D k\left(\left|\xi\cdot e\right|\right)\,\mathrm{d}\mu\le b
 \qquad\text{for every unit vector }e .
\end{equation}

We next estimate the pieces around the selected directions. For
\(\rho<\tau<R\), we call each of the sets \(C\left(e_i,\tau\right)\)
a \emph{core}. For almost every
\(\tau\) the core boundaries in \(\Omega\) are smooth and meet
\(\partial\Omega\) transversely. Indeed apply Sard's theorem
\cite{Sard} to the finitely many smooth functions
\(\left|\xi\cdot e_i\right|^2\) both in the interior and on the boundary,
using that \(\cos^2\tau\) has nonzero derivative on \(\left(\rho,R\right)\).
At an intersection, transversality means that the two boundary
normals are independent. The implicit function theorem then gives
coordinates in which the region is locally a quadrant. In particular
the pieces are Lipschitz and the intersections of faces have zero
surface measure.

We record here a fact needed when we vary \(\tau\). If \(0<t<R\), the closest center \(e_i\) is unique.
For each spatial derivative, the component of \(e_i\) perpendicular
to \(\xi\) has length \(\sin t\), and
\(\partial_j\xi\perp\xi\). Differentiating
\(\cos t=\left|\xi\cdot e_i\right|\) therefore gives
\(\left|\partial_jt\right|\le\left|\partial_j\xi\right|\), so \(\left|\nabla t\right|\le\left|\nabla\xi\right|\).

Fix a regular radius \(\tau\) and let \(E=C\left(e_i,\tau\right)\).
Write \(m=m_E\), \(v=v\left(E\right)\) and \(D=\left(m-1\right)_+\).
By \eqref{eq:iso},
\[
 \frac34m=m\cos^2 R\le\int_E\left|\xi\cdot e_i\right|^2\,\mathrm{d}\mu\le1.
\]
Thus \(m\le4/3\) and \(D\le m/4\). We claim that
\begin{equation}\label{eq:core}
 \mathcal R\left(E\right)\ge\frac18 A_E-\frac{\delta}{4}m .
\end{equation}

Let \(\phi\) be a normalized first eigenfunction on \(E\). Extend it by
zero as an element of \(L^2\left(\Omega\right)\). Bessel's inequality for
the orthonormal family \(u_1,\ldots,u_N\) gives
\[
 c_j=\int_E u_j\phi\,\mathrm{d}x,\qquad
 \sum_{j=1}^N c_j^2\le 1 .
\]
Consequently, the sum of the squared \(L^2\left(E\right)\) norms of
the functions \(u_j-c_j\phi\) is \(m-\sum_j c_j^2\ge D\).
Each of these functions is orthogonal to \(\phi\) on \(E\);
by the weak eigenvalue equation the two terms in the decomposition
\(u_j=c_j\phi+\left(u_j-c_j\phi\right)\) are also orthogonal with
respect to the Robin form. Writing \(\lambda_j=\lambda_j\left(E,a\right)\), the min--max principle yields
\begin{align*}
 Q_E\left(U\right)
 &\ge m\lambda_1+D\left(\lambda_2-\lambda_1\right)\\
 &=\left(m-2D\right)\lambda_1+D\left(\lambda_1+\lambda_2\right)\\
 &\ge mL\left(v\right)+\left(2aK\log2-\delta\right)D .
\end{align*}
The last step uses \(m-2D\ge0\), \eqref{eq:twobounds} and \eqref{eq:pair}.
The argument also covers \(\lambda_1=\lambda_2\).

We now have two lower bounds for the same quantity. The preceding
one takes account of the excess mass \(D\), whereas the bound
\(Q_E\left(U\right)\ge mL\left(v\right)+A_E\) retains the direction
energy. We need both. Multiply the former by \(7/8\), the latter by
\(1/8\), and add. Using \(m\log\left(s_E/m\right)\le s_E-m\) in \eqref{eq:excess} yields
\[
 \mathcal R\left(E\right)\ge\frac18 A_E+
 aK\left(\frac74\left(\log 2\right)D-m\log m\right)-\frac78\delta D.
\]
For \(m\le1\) the expression in parentheses is nonnegative. For
\(1<m\le4/3\), the inequality
\(2\log m\le m-1/m\), obtained by differentiation, gives
\[
 m\log m\le\frac{m^2-1}{2}\le\frac76\left(m-1\right)
          \le\frac76D\le\frac74\left(\log2\right)D .
\]
Here \(\log2\ge2/3\) follows by integrating the tangent line to
\(1/t\) at \(t=3/2\) over \(\left[1,2\right]\).
Using \(D\le m/4\) proves \eqref{eq:core}.

It remains to estimate the energy on the complement of the cores.
There we shall need a positive multiple of the mass in order to
control the integrals over the common boundaries. For this purpose we use the stopping
condition \eqref{eq:capbound}.

\subsection{An estimate on the remaining directions}\label{sec:far}

Let \(\tau\in\left(\rho,R\right)\) be a regular value as in
Section~\ref{sec:core}, and put
\(D_{\tau}=\left\{x\in\Omega:t\left(x\right)>\tau\right\}\).
It remains to estimate the contribution of \(D_{\tau}\). We shall
deduce from \eqref{eq:capbound} that
\begin{equation}\label{eq:far}
 \mathcal R\left(D_{\tau}\right)\ge A_{D_{\tau}}
       +\frac a4\mu\left(D_{\tau}\right)
       -a\left(H+1/H\right)\int_{D_{\tau}}z\,\mathrm{d}\mu .
\end{equation}
We shall use the positive term
\(a\mu\left(D_{\tau}\right)/4\) together with the direction energy
to estimate the integrals over the common boundaries
of \(D_{\tau}\) and the cores. For the moment these boundaries are
included in the Robin form on \(D_{\tau}\). We may suppose
that \(D_{\tau}\) is nonempty.

We shall apply \eqref{eq:scalar} to a family of open subsets of
\(D_{\tau}\) and then take the mean. We want each point to belong to
the chosen set with the same probability, whereas two points whose
directions are nearly orthogonal should seldom belong to it together.

Let \(g\in\mathbb R^N\) be a vector of independent standard normal
random variables. We denote by \(\mathbb P\) and \(\mathbb E\) the
probability and expectation corresponding to the density
\(\left(2\pi\right)^{-N/2}e^{-\left|g\right|^2/2}\), and put
\[
 \varphi\left(t\right)=\frac{e^{-t^2/2}}{\sqrt{2\pi}},\qquad
 \overline\Phi\left(t\right)=\int_t^\infty\varphi\left(y\right)\,\mathrm{d}y,
 \qquad p=\overline\Phi\left(H\right).
\]
Since \(w\) is positive on the compact set \(\overline\Omega\), we may
choose a neighborhood \(\mathcal O\) of \(\overline\Omega\) on which
\(\xi\) is smooth and of unit length. Let
\[
 Y_g\left(x\right)=g\cdot\xi\left(x\right),\qquad
 G_g=\left\{x\in\mathcal O:Y_g\left(x\right)>H\right\}.
\]
For every \(x\in\mathcal O\), the random variable \(Y_g\left(x\right)\)
has the standard normal distribution, by rotational invariance. In
particular \(\mathbb P\left(x\in G_g\right)=p\), a fact which we shall
also use for \(x\in\partial\Omega\).

Now let \(x,y\in\mathcal O\) and write
\(u=\left|\xi\left(x\right)\cdot\xi\left(y\right)\right|\).
We first prove that
\begin{equation}\label{eq:joint}
 \frac{\mathbb P\left(x,y\in G_g\right)}{p}
 \le J\left(u\right)+\varepsilon,\qquad
 J\left(u\right)=\frac14u^2+\frac34k\left(u\right),\qquad
 \varepsilon=e^{-H^2/6}.
\end{equation}
Indeed, if \(x,y\in G_g\), then
\(Y_g\left(x\right)+Y_g\left(y\right)>2H\).
The sum is a centered Gaussian random variable with variance
\[
 \left|\xi\left(x\right)+\xi\left(y\right)\right|^2
 =2+2\xi\left(x\right)\cdot\xi\left(y\right)\le2\left(1+u\right).
\]
If the variance is zero, the event is empty. Otherwise, dividing by
the standard deviation, we bound the left side of
\eqref{eq:joint} by
\[
 \frac{\overline\Phi\left(H\sqrt{2/\left(1+u\right)}\right)}
      {\overline\Phi\left(H\right)}
 \le \exp\left(-\frac{H^2\left(1-u\right)}{2\left(1+u\right)}\right).
\]
To see the last inequality, let
\(b'=H\left(\sqrt{2/\left(1+u\right)}-1\right)\ge0\).
A change of variable in the numerator gives
\[
 \int_H^\infty \varphi\left(y+b'\right)\,\mathrm{d}y
 \le e^{-Hb'-\left(b'\right)^2/2}\int_H^\infty\varphi\left(y\right)\,\mathrm{d}y ,
 \qquad Hb'+\left(b'\right)^2/2=\frac{H^2\left(1-u\right)}{2\left(1+u\right)} .
\]
If \(u\le1/2\), the exponential is bounded above by \(\varepsilon\).
If \(u\ge1/2\), put \(v=1-u^2\). Since \(H\ge16\), we have
\[
 \frac{H^2\left(1-u\right)}{2\left(1+u\right)}
 =\frac{H^2v}{2\left(1+u\right)^2}\ge32v .
\]
It suffices, therefore, to compare \(e^{-32v}\) with \(J\) on
\(\left[0,3/4\right]\). As a function of \(v\), \(J\) is affine on
either side of \(v_0=\sin^2\rho=\left(2-\sqrt3\right)/4\) and takes
the values \(1,\left(1-v_0\right)/4,1/16\) at \(0,v_0,3/4\),
respectively. Since \(1/16<v_0<1/4\),
\[
 e^{-32v_0}< e^{-2}<3/16<\left(1-v_0\right)/4,\qquad
 e^{-24}<1/16 .
\]
The desired comparison follows by convexity of \(e^{-32v}\) on
each of the two intervals. This proves \eqref{eq:joint}.

We first work on a nonempty open subset \(P\) of \(D_{\tau}\) with
\(s_P\le V\). Near each point of \(\partial P\) we assume that \(P\)
is given by finitely many smooth inequalities
\(\psi_i>0\), and that the gradients of those \(\psi_i\) which vanish
at the point are linearly independent. The implicit function theorem
then gives local coordinates in which \(P\) is an orthant. In
particular, \(P\) has Lipschitz boundary. Locally, the points at which
exactly the same constraints are active form a stratum. We regard
the interior as a stratum as well. This description applies to \(D_{\tau}\):
at most one angular constraint can be active at a point, and its
level surface meets \(\partial\Omega\) transversely by the choice
of \(\tau\).

Denote the mass and relative volume of \(P\) by \(M=m_P\) and
\(S=s_P\), respectively, and put
\[
 E_g=P\cap G_g,\qquad m_g=m_{E_g},\qquad s_g=s_{E_g}.
\]
The choice of \(J\) in \eqref{eq:joint} can now be explained.
Its first term is estimated by orthonormality, and its second by
the choice of the centers. Indeed, \(P\subset\left\{t>\rho\right\}\),
so \eqref{eq:iso} and \eqref{eq:capbound} give, for any unit vector \(e\),
\[
 \int_P J\left(\left|e\cdot\xi\right|\right)\,\mathrm{d}\mu
 \le\frac14+\frac34 b=\frac34=:\beta .
\]
The essential point is that \(\beta<1\). By Fubini's theorem and
\eqref{eq:joint}, we obtain
\begin{equation}\label{eq:moments}
 \mathbb E m_g=pM,\qquad
 \mathbb E s_g=pS,\qquad
 \mathbb E m_g^2\le pM\left(\beta+\varepsilon M\right).
\end{equation}
The first two equalities follow from
\(\mathbb P\left(x\in G_g\right)=p\). For the last inequality,
we integrate over \(P\times P\), taking \(e=\xi\left(x\right)\) in
the preceding estimate:
\begin{align*}
 \frac{\mathbb E m_g^2}{p}
 &=\int_P\int_P \frac{\mathbb P\left(x,y\in G_g\right)}p
               \,\mathrm{d}\mu\left(y\right)\,\mathrm{d}\mu\left(x\right)\\
 &\le\int_P\left(\beta+\varepsilon M\right)\,\mathrm{d}\mu\left(x\right).
\end{align*}

We have imposed an upper bound on \(S\), whereas the error in
\eqref{eq:moments} involves \(M\). Even a set of small volume may
carry a large mass. It is here that we use the logarithm in
\eqref{eq:scalar}.

We agree to set \(m_g\log s_g=0\) if \(E_g\) is empty. Since \(w\) is
bounded above and bounded away from zero on \(\overline\Omega\),
\(m_g\) and \(s_g\) are comparable, so that \(m_g\log s_g\) is
integrable. Now \(m_g/\left(pM\right)\) has mean one. Applying
Jensen's inequality to the logarithm of \(\sqrt{s_g}\) with this
weight, then the Cauchy--Schwarz inequality and \eqref{eq:moments},
we obtain
\begin{align*}
 \frac{\mathbb E\left(m_g\log s_g\right)}{pM}
 &\le 2\log\left(\frac{\mathbb E\left(m_g\sqrt{s_g}\right)}{pM}\right)
 \le \log\left(\frac{\mathbb E m_g^2\,\mathbb E s_g}{p^2M^2}\right)\\
 &\le \log\beta+\log\left(\frac S M+\frac{\varepsilon S}{\beta}\right)
 \le\log\beta+\frac S M-1+\frac{\varepsilon V}{\beta}.
\end{align*}
Here we have used \(\log x\le x-1\) and \(S\le V\) in the last step.
On multiplying by \(M\), we see that the term \(S-M\) cancels
the contribution of the linear correction in \eqref{eq:excess}.
Since \(\mathbb E A_{E_g}=pA_P\), taking the mean in
\eqref{eq:scalar} gives
\begin{equation}\label{eq:averaged}
 \frac1p\mathbb E\mathcal R\left(E_g\right)
 \ge A_P+aK\left(\log\frac43-\frac{\varepsilon V}{\beta}\right)M .
\end{equation}
For this application of \eqref{eq:scalar} we must check that almost
every nonempty \(E_g\) has Lipschitz boundary. We now do so and
estimate the Robin integral on the part of its boundary inside \(P\).

Restrict \(x\) to any one of the strata of \(\overline P\).
The differential of
\(\left(x,g\right)\mapsto g\cdot\xi\left(x\right)-H\)
with respect to \(g\) is nonzero, since \(\left|\xi\right|=1\).
Thus its zero set is a smooth manifold. Consider the projection
of this manifold onto the \(g\) variable. Its differential is
surjective precisely when the differential of \(Y_g\) along the
stratum is nonzero: indeed, a prescribed variation of \(g\) must
be compensated by a variation of \(x\) tangent to the stratum.
By Sard's theorem \cite{Sard}, for almost every \(g\) the value \(H\)
is regular for the restriction of \(Y_g\) to every stratum.
It follows that adjoining the inequality \(Y_g>H\) to those
defining \(P\) preserves the independence of the active gradients.
This proves the desired assertion for \(E_g=P\cap G_g\), and the
same argument applies to \(D_{\tau}\cap G_g\).

Let us estimate
\[
 B_g\left(P\right)=\int_{P\cap\left\{Y_g=H\right\}}w^2\,\mathrm{d}\sigma .
\]
Let \(\mathbf1_A\) denote the indicator of \(A\). For each regular \(g\),
the coarea formula \cite[Chapter~3]{EG} gives
\[
 B_g\left(P\right)=\lim_{\eta\downarrow0}\frac1{2\eta}
 \int_P\mathbf1_{\left\{\left|Y_g-H\right|<\eta\right\}}
                       \left|\nabla Y_g\right|\,\mathrm{d}\mu .
\]
Since the level \(H\) is prescribed, we justify the limit. Near each
point of \(\overline P\) at which \(Y_g=H\), we may take \(Y_g-H\)
and the active defining functions of \(P\) as part of a system of
local coordinates. In these coordinates the inequalities defining
\(P\) are independent of the first coordinate. A partition of unity
on the compact level set in \(\overline P\) and dominated convergence
therefore give continuity of the weighted areas at \(H\). If the level
set is empty in \(\overline P\), the integral vanishes for all
sufficiently small \(\eta\).

For fixed \(x\), the random variables \(Y_g\left(x\right)\) and
\(\nabla Y_g\left(x\right)\) are independent. Indeed, the former
depends only on the projection of \(g\) onto the line spanned by
\(\xi\), the latter only on its projection onto the orthogonal
complement, since \(\xi\cdot\partial_j\xi=0\). These projections are
independent by the product form of the Gaussian density in any
orthonormal basis. Moreover,
\[
 \mathbb E\left|\nabla Y_g\right|
 \le\left(\mathbb E\left|\nabla Y_g\right|^2\right)^{1/2}
 =\left(\sum_{j=1}^d\left|\partial_j\xi\right|^2\right)^{1/2}=z .
\]
Consequently, by Fatou's lemma and Fubini's theorem,
\[
 \mathbb E B_g\left(P\right)
 \le\lim_{\eta\downarrow0}
 \frac{\int_{H-\eta}^{H+\eta}\varphi\left(y\right)\,\mathrm{d}y}{2\eta}
     \int_P z\,\mathrm{d}\mu
 =\varphi\left(H\right)\int_P z\,\mathrm{d}\mu .
\]
On the other hand, integration by parts yields
\(p=\varphi\left(H\right)/H-\int_H^\infty
 \varphi\left(y\right)y^{-2}\,\mathrm{d}y\ge\varphi\left(H\right)/H-p/H^2\).
Hence
\begin{equation}\label{eq:surface}
 \frac{\mathbb E B_g\left(P\right)}{p}
 \le\left(H+1/H\right)\int_P z\,\mathrm{d}\mu .
\end{equation}

We can now pass from \(E_g\) to \(P\). For almost every \(g\),
\[
 \int_{\partial E_g}w^2\,\mathrm{d}\sigma
 =\int_{\partial P}\mathbf1_{\left\{Y_g>H\right\}}w^2\,\mathrm{d}\sigma
  +B_g\left(P\right).
\]
Indeed, the two portions of the boundary meet transversely along a
set of zero surface measure. Here \(B_g\left(P\right)\) occurs only
once, since we have retained only one side of the level surface.
In \eqref{eq:interface} we used both sides. Each point of \(\overline P\) belongs to
\(G_g\) with probability \(p\). Hence
\[
 \frac1p\mathbb E\mathcal R\left(E_g\right)
 =\mathcal R\left(P\right)+\frac ap\mathbb E B_g\left(P\right) .
\]
In view of \eqref{eq:averaged} and \eqref{eq:surface}, we conclude that
\begin{equation}\label{eq:piece}
 \mathcal R\left(P\right)\ge A_P+
 aK\left(\log\frac43-\frac{\varepsilon V}{\beta}\right)m_P
 -a\left(H+1/H\right)\int_P z\,\mathrm{d}\mu .
\end{equation}

If \(N=2\), we may take \(P=D_{\tau}\) in \eqref{eq:piece}, since
\(s_{D_{\tau}}\le2\le V\) whatever the value of \(T\).
For \(N=n\), the bound \(s_{D_{\tau}}\le n\) need not suffice.
We therefore intersect \(D_{\tau}\) with a ball of fixed radius and
integrate with respect to its center. The radius must be large enough
for the extra boundary integral to be absorbed by the positive term
in \eqref{eq:piece}.

More precisely, let \(l=64d\) and put
\[
 P_y=D_{\tau}\cap B_l\left(y\right),\qquad
 \mathrm{d}\nu_l\left(y\right)=\frac{\mathrm{d}y}{\omega_d l^d}.
\]
Since \(T=1\) in this case, \(s_{P_y}\le\min\left\{n,l^d\right\}=V\).
For almost every \(y\) the sphere is transverse to every boundary
stratum of \(D_{\tau}\). Indeed, we may repeat the preceding
projection argument with \(\left|x-y\right|^2-l^2\), whose derivative
with respect to \(y\) does not vanish on its zero set. Thus
\eqref{eq:piece} applies to almost every nonempty \(P_y\).

We integrate this inequality with respect to \(\nu_l\), taking all
terms to be zero if \(P_y\) is empty. Since
\(\int_{\mathbb R^d}\mathbf1_{B_l\left(y\right)}\left(x\right)
 \,\mathrm{d}\nu_l\left(y\right)=1\), we recover every integral
over \(D_{\tau}\) or its boundary exactly once. It remains to compute
the contribution of the spheres. Put \(\psi=w^2\mathbf1_{D_{\tau}}\),
extended by zero outside \(\Omega\). Parametrizing the spheres and
applying Fubini's theorem, we find
\begin{align*}
 \int_{\mathbb R^d}\int_{\partial B_l\left(y\right)\cap D_{\tau}}
          w^2\,\mathrm{d}\sigma\,\mathrm{d}\nu_l\left(y\right)
 &=\frac{1}{\omega_d l}\int_{\mathbb S^{d-1}}\int_{\mathbb R^d}
    \psi\left(y+l\vartheta\right)\,\mathrm{d}y\,\mathrm{d}\sigma\left(\vartheta\right)\\
 &=\frac d l\mu\left(D_{\tau}\right).
\end{align*}
Here \(\mathbb S^{d-1}\) denotes the unit sphere, of area \(d\omega_d\).
Thus, to obtain a lower bound for \(\mathcal R\left(D_{\tau}\right)\),
we must subtract \(a\mu\left(D_{\tau}\right)/64\) from the integrated
right side of \eqref{eq:piece}. No subtraction is needed when
\(N=2\).

Finally, \(H^2\ge6\log\left(128V\right)\) gives
\(\varepsilon V/\beta\le1/96\). Integrating the tangent line to
\(1/t\) at the midpoint of \(\left[1,4/3\right]\), we get
\(\log\left(4/3\right)\ge2/7\). Recalling that \(K\ge63/64\), we see
that in both cases the coefficient of \(a\mu\left(D_{\tau}\right)\)
is at least
\[
 \frac{63}{64}\left(\frac27-\frac1{96}\right)-\frac1{64}>\frac14 .
\]
This proves \eqref{eq:far}.

\subsection{The contribution of the common interfaces}\label{sec:assembly}

We can now put together the estimates of the preceding two sections.
There is still a difficulty. The positive term in \eqref{eq:far}
is proportional to the mass of \(D_\tau\), and this mass may be
arbitrarily small. We shall therefore average with respect to
\(\tau\), choosing the distribution so that the contribution of
the interfaces can be estimated by this mass and the direction
energy together.

For each regular radius \(\tau\), let
\[
 S_{\tau}=\int_{\Omega\cap\left\{t=\tau\right\}}w^2\,\mathrm{d}\sigma .
\]
The cores and \(D_{\tau}\) cover \(\Omega\) up to these interfaces. By
\eqref{eq:interface}, \eqref{eq:core} and \eqref{eq:far},
\begin{align*}
 \mathcal R\left(\Omega\right)+\frac N4\delta
 &\ge \frac18\int_{\left\{t<\tau\right\}} z^2\,\mathrm{d}\mu
 +\int_{\left\{t>\tau\right\}}\left[z^2+\frac a4
               -a\left(H+1/H\right)z\right]\mathrm{d}\mu-2a S_{\tau} .
\end{align*}
We have used the fact that the cores are disjoint, so that
\(\sum_i m_{C\left(e_i,\tau\right)}\le N\). The factor two in
the last term comes from counting each interface once on the
boundary of a core and once on that of \(D_\tau\).

Let us choose \(\tau\) at random in \(\left[\rho,R\right]\) with
an absolutely continuous distribution function \(F\). At a point
\(x\) such that \(t\left(x\right)=t\), the probability of belonging
to \(D_\tau\) is \(F\left(t\right)\). The coefficient of \(z^2\)
after averaging is consequently
\[
 W\left(t\right)=\frac18\left(1-F\left(t\right)\right)+F\left(t\right)
                =\frac{1+7F\left(t\right)}8 .
\]
The two positive terms in the integrand are now \(Wz^2\) and
\(aF/4\). The coarea formula gives a term involving \(F'z\)
for the averaged interface integral. This suggests
choosing \(F\) so that \(F'\) is bounded by a constant times
\(\sqrt{FW}\). In particular, a uniform distribution of \(\tau\)
would not give this bound near \(\rho\).

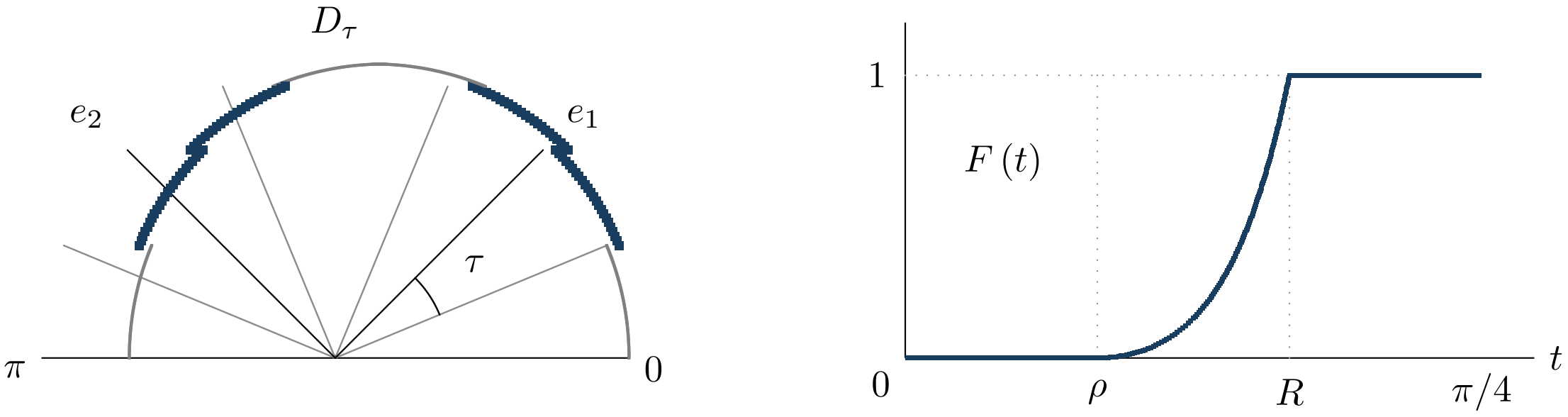
\begin{figure}[htbp]
\centering
\setlength{\unitlength}{1pt}
\begin{picture}(398,125)
\footnotesize
\put(92,24){\makebox(0,0){\(\cdot\)}}
\put(14,24){\line(1,0){156}}
\put(10,21){\makebox(0,0)[r]{\(\pi\)}}
\put(174,21){\makebox(0,0)[l]{\(0\)}}
{\color{black!45}
\qbezier(19.94,53.85)(55.97,38.93)(92,24)
\qbezier(62.15,96.06)(77.07,60.03)(92,24)
\qbezier(121.85,96.06)(106.93,60.03)(92,24)
\qbezier(164.06,53.85)(128.03,38.93)(92,24)}
\qbezier(92,24)(119.58,51.58)(147.15,79.15)
\qbezier(92,24)(64.42,51.58)(36.85,79.15)
\put(26,88){\makebox(0,0){\(e_2\)}}
\put(158,88){\makebox(0,0){\(e_1\)}}
\put(92,113){\makebox(0,0){\(D_{\tau}\)}}
\put(129,49){\makebox(0,0){\(\tau\)}}
\qbezier(113.21,45.21)(117.43,41.00)(119.72,35.48)
{\color{black!50}\linethickness{0.8pt}\qbezier(170,24)(170,39.52)(164.06,53.85)}
{\color{ink}\linethickness{2.4pt}\qbezier(164.06,53.85)(158.13,68.18)(147.15,79.15)}
{\color{ink}\linethickness{2.4pt}\qbezier(147.15,79.15)(136.18,90.13)(121.85,96.06)}
{\color{black!50}\linethickness{0.8pt}\qbezier(121.85,96.06)(107.52,102)(92,102)}
{\color{black!50}\linethickness{0.8pt}\qbezier(92,102)(76.48,102)(62.15,96.06)}
{\color{ink}\linethickness{2.4pt}\qbezier(62.15,96.06)(47.82,90.13)(36.85,79.15)}
{\color{ink}\linethickness{2.4pt}\qbezier(36.85,79.15)(25.87,68.18)(19.94,53.85)}
{\color{black!50}\linethickness{0.8pt}\qbezier(19.94,53.85)(14,39.52)(14,24)}
\put(92,2){\makebox(0,0){(a) Directions at a fixed radius}}
\put(220,24){\line(1,0){167}}
\put(220,24){\line(0,1){89}}
\put(215,99){\makebox(0,0)[r]{\(1\)}}
\put(216,17){\makebox(0,0)[r]{\(0\)}}
\put(391,24){\makebox(0,0)[l]{\(t\)}}
\put(271,15){\makebox(0,0){\(\rho\)}}
\put(322,15){\makebox(0,0){\(R\)}}
\put(373,15){\makebox(0,0){\(\pi/4\)}}
{\color{black!42}
\qbezier[35](220,99)(271,99)(322,99)
\qbezier[26](322,24)(322,61.5)(322,99)
\qbezier[26](271,24)(271,61.5)(271,99)}
\put(246,76){\makebox(0,0){\(F\left(t\right)\)}}
{\color{ink}\linethickness{1.25pt}
\put(220,24){\line(1,0){51}}
\qbezier(271,24)(273.125,23.999)(275.25,24.233)
\qbezier(275.25,24.233)(277.375,24.466)(279.5,24.952)
\qbezier(279.5,24.952)(281.625,25.437)(283.75,26.216)
\qbezier(283.75,26.216)(285.875,26.993)(288,28.127)
\qbezier(288,28.127)(290.125,29.259)(292.25,30.835)
\qbezier(292.25,30.835)(294.375,32.41)(296.5,34.547)
\qbezier(296.5,34.547)(298.625,36.681)(300.75,39.531)
\qbezier(300.75,39.531)(302.875,42.377)(305,46.131)
\qbezier(305,46.131)(307.125,49.881)(309.25,54.78)
\qbezier(309.25,54.78)(311.375,59.675)(313.5,66.014)
\qbezier(313.5,66.014)(315.625,72.349)(317.75,80.489)
\qbezier(317.75,80.489)(319.875,88.624)(322,99)
\put(322,99){\line(1,0){51}}}
\put(303,2){\makebox(0,0){(b) Probability of lying outside the cores}}
\end{picture}
\caption{The angular cut. In (a) antipodal vectors represent the
same line, so the two endpoints of the semicircle are identified.
For two perpendicular centers and \(\tau=\pi/8\), the thick arcs
represent the angular caps whose inverse images are the cores.
In (b) \(t\) denotes the angle to the nearer center.
Only points with \(\rho<t<R\) can change sides.}
\label{fig:radius}
\end{figure}

The square of a cubic polynomial will suffice. Let
\[
 f\left(x\right)=\frac{2x+x^3}{3},\qquad
 F\left(t\right)=
 \begin{cases}
 0,&t\le\rho,\\
 f\left(\dfrac{t-\rho}{R-\rho}\right)^2,&\rho<t<R,\\
 1,&t\ge R .
 \end{cases}
\]
Since \(f\) increases from zero to one on \(\left[0,1\right]\),
this defines an absolutely continuous distribution. Moreover,
\[
 4\left(1+7f\left(x\right)^2\right)-9f'\left(x\right)^2
 =\frac{x^2}{9}\left(4+31x^2+28x^4\right)\ge0 .
\]
Thus, for \(x=\left(t-\rho\right)/\left(R-\rho\right)\) in the transition interval,
\[
 2F'\left(t\right)=\frac{4f\left(x\right)f'\left(x\right)}{R-\rho}
 \le\frac{8\sqrt8}{3\left(R-\rho\right)}\sqrt{FW}
 =\frac{64\sqrt2}{\pi}\sqrt{FW}<30\sqrt{FW}.
\]
The exceptional values of \(\tau\) form a set of probability zero.
Figure~\ref{fig:radius} illustrates the construction for two
orthogonal directions.

On \(\rho<t<R\) the closest center is unique and
\(\left|\nabla t\right|\le z\), as shown in Section~\ref{sec:core}.
Averaging \(S_{\tau}\) by coarea \cite[Chapter~3]{EG} gives
\[
 \int_\rho^R S_{\tau} F'\left(\tau\right)\,\mathrm{d}\tau
 =\int_{\left\{\rho<t<R\right\}} F'\left(t\right)
                         \left|\nabla t\right|\,\mathrm{d}\mu
 \le\int_\Omega F'\left(t\right)z\,\mathrm{d}\mu ,
\]
where we set \(F'=0\) outside the open transition interval.
If no center was chosen, \(t=\pi/2\) and both sides are zero.
It remains to average the inequality at the beginning of the
section. In the second line below we use \(F\le\sqrt{FW}\),
which follows from \(0\le F\le W\), and the bound on \(2F'\)
just proved. Omitting the argument \(t\), we obtain
\begin{align*}
 \mathcal R\left(\Omega\right)+\frac N4\delta
 &\ge\int_\Omega\left[Wz^2+\frac a4F
           -a\left(\left(H+1/H\right)F+2F'\right)z\right]\mathrm{d}\mu\\
 &\ge\int_\Omega\left[Wz^2+\frac a4F
           -a\left(H+31\right)\sqrt{FW}\,z\right]\mathrm{d}\mu .
\end{align*}
The integrand in the second line equals
\[
 a\left(\frac{\sqrt F}{2}-\left(H+31\right)\sqrt W\,z\right)^2
 +\left[1-a\left(H+31\right)^2\right]Wz^2 .
\]
Since \(W\ge1/8\) and \(a\le\left(H+32\right)^{-2}\), the second
term alone is bounded below by \(\gamma z^2\), with \(\gamma\)
as in \eqref{eq:strong}. Integration with respect to \(\mu\)
proves Proposition~\ref{prop:form} in the smooth case.

\section{Approximation by smooth domains}\label{sec:pass}

It remains to remove the smoothness assumptions made in the proof of
\eqref{eq:strong}. Since this is an inequality for the quadratic form,
we may first fix the test functions and approximate the open set.
For the Robin term we need convergence of the surface integrals.
As the test functions may be taken to have compact support, it suffices
to require this convergence locally, even when the boundary has
infinite surface measure.

\begin{lemma}\label{lem:approx}
Let \(E\) be an open set of finite positive volume with locally
Lipschitz boundary. Denote by \(C_c\left(\mathbb R^d\right)\) the space
of continuous functions with compact support. There exists a sequence
of bounded open sets \(E_j\) with smooth boundary such that
\begin{equation}\label{eq:approx}
 \left|E_j\right|=\left|E\right|,\qquad \left|E_j\triangle E\right|\longrightarrow0,\qquad
 \int_{\partial E_j}\eta\,\mathrm{d}\sigma
       \longrightarrow\int_{\partial E}\eta\,\mathrm{d}\sigma
       \quad\text{for all }\eta\in C_c\left(\mathbb R^d\right).
\end{equation}
\end{lemma}
\begin{proof}
Let \(P_F=\left|D\mathbf1_F\right|\) denote the perimeter measure of
\(F\), that is, the total variation of the distributional derivative
of its characteristic function. For an open set with locally Lipschitz
boundary, \(P_F\) coincides with surface measure on \(\partial F\) and
is finite on compact sets \cite[Chapter~3]{AFP}. Thus, although \(E\)
need not have finite perimeter, \(F_k=E\cap B_{k+1}\) does, and
\(P_{F_k}=P_E\) in \(B_k\).

Fix \(k\). By the approximation theorem for sets of finite perimeter
\cite[Theorem~13.8 and Remark~13.9]{Maggi}, there exist bounded open
sets \(F_{k,j}\) with smooth boundary such that
\[
 \left|F_{k,j}\triangle F_k\right|\longrightarrow0,\qquad
 P_{F_{k,j}}\left(\mathbb R^d\right)\longrightarrow
 P_{F_k}\left(\mathbb R^d\right).
\]
The convergence in \(L^1\) of the characteristic functions implies
convergence of their derivatives in the sense of distributions.
As the total variations are bounded, the derivatives converge in the
weak star topology of vector measures. In view of the convergence of
the total variation norms, Reshetnyak's continuity theorem \cite[Theorem~2.39]{AFP}
gives convergence of \(P_{F_{k,j}}\) to \(P_{F_k}\) against every
function in \(C_c\left(\mathbb R^d\right)\).

We now choose a diagonal sequence. For each positive integer \(m\),
take a countable dense subset of \(C_c\left(B_m\right)\) for the
uniform norm. Enumerate the union of these families, including also,
for each \(m\), a nonnegative continuous function of compact support
equal to one on \(B_m\). Choose \(j\) so large that \(V_k=F_{k,j}\)
satisfies \(\left|V_k\triangle F_k\right|<1/k\) and the integrals of
each of the first \(k\) functions against \(P_{V_k}\) and \(P_{F_k}\)
differ by less than \(1/k\). Since
\(\left|E\setminus B_{k+1}\right|\to0\), we get
\(\left|V_k\triangle E\right|\to0\). For each function in the list
the support lies in \(B_k\) for all sufficiently large \(k\), where
\(P_{F_k}\) agrees with \(P_E\). We thus have convergence for every
function in the list. The cutoffs give a uniform bound for
\(P_{V_k}\left(B_m\right)\) for each \(m\), and uniform approximation
gives the assertion for all continuous functions of compact support.

It remains to impose the volume constraint. Discarding finitely many
terms if necessary, we may assume that \(\left|V_k\right|>0\).
Put \(\tau_k=\left(\left|E\right|/\left|V_k\right|\right)^{1/d}\)
and \(E_k=\tau_k V_k\). Then \(\tau_k\to1\) and
\[
 \left|E_k\triangle E\right|
 \le\tau_k^d \left|V_k\triangle E\right|+\left|\tau_k E\triangle E\right|\longrightarrow0
\]
by continuity of dilations in \(L^1\), which follows by density of
continuous functions of compact support. Moreover, for any
\(\eta\in C_c\left(\mathbb R^d\right)\),
\[
 \int_{\partial E_k}\eta\,\mathrm{d}\sigma
 =\tau_k^{d-1}\int_{\partial V_k}\eta\left(\tau_k x\right)\,\mathrm{d}\sigma\left(x\right)
 \longrightarrow\int_{\partial E}\eta\,\mathrm{d}\sigma .
\]
Indeed, the functions \(\eta\left(\tau_k\,\cdot\right)\) converge
uniformly to \(\eta\) and have their supports in a fixed compact set
on which the surface measures are uniformly bounded. This proves
\eqref{eq:approx}.
\end{proof}

We also need a semicontinuity property of the direction energy.
For \(z\in\mathbb R^N\) and \(P\in\mathbb R^{N\times d}\), put
\[
 \Psi\left(z,P\right)=
 \begin{cases}
  \left|\left(I_N-zz^{\mathsf T}/\left|z\right|^2\right)P\right|^2,&z\ne0,\\
  0,&z=0 .
 \end{cases}
\]
The function \(\Psi\) is continuous for \(z\ne0\). It is lower
semicontinuous at every \(\left(0,P\right)\), since it is nonnegative
and vanishes there. Recalling from \eqref{eq:A} that
\(A_E\left(U\right)=\int_E\Psi\left(U,\nabla U\right)\,\mathrm{d}x\),
we deduce that if \(U_j\to U\) strongly in
\(H^1\left(E;\mathbb R^N\right)\), then
\begin{equation}\label{eq:lsc}
 A_E\left(U\right)\le\liminf_j A_E\left(U_j\right).
\end{equation}
Indeed, from a subsequence realizing the lower limit we can extract
a further subsequence along which the functions and their first
derivatives converge almost everywhere. Fatou's lemma then gives
\eqref{eq:lsc}.

\begin{proof}[Proof of Proposition~\ref{prop:form}]
Throughout the proof of \eqref{eq:strong} we keep \(N\), the volume
and the parameter \(a\) fixed. In particular \(T,\gamma\) and the
number \(\delta\) defined by \eqref{eq:delta} do not vary.

We shall repeatedly use the following observation. Let \(Z\) have
positive definite Gram matrix
\(B=\int_E ZZ^{\mathsf T}\,\mathrm{d}x\).
Applying the Gram--Schmidt procedure \cite{HJ} to the components of
\(Z\) in their given order, we obtain \(PZ\) with
\(PBP^{\mathsf T}=I_N\). The first component is merely divided by its
norm, so its sign is preserved. By continuity, \(P\to I_N\) as
\(B\to I_N\).

Suppose first that \(\Omega\) is bounded with smooth boundary and
that \(U\) is smooth in a neighborhood of \(\overline\Omega\). We
may now allow \(U\) to vanish. Indeed, by continuity, \(u_1\ge0\)
on \(\overline\Omega\). Replace \(u_1\) by \(u_1+\epsilon\) and
orthonormalize. For all sufficiently small \(\epsilon>0\) the first
component is strictly positive on \(\overline\Omega\), and the new
family tends to \(U\) in the form norm as \(\epsilon\downarrow0\).
Applying the result of Section~\ref{sec:assembly} and using
\eqref{eq:lsc}, we obtain \eqref{eq:strong} for \(U\).

Let now \(\Omega\) be an arbitrary admissible set and fix
\(Z\in C_c^\infty\left(\mathbb R^d;\mathbb R^N\right)\) with
\(Z_1\ge0\) on \(\mathbb R^d\) and Gram matrix \(I_N\) on \(\Omega\).
Choose \(\Omega_j\) as in Lemma~\ref{lem:approx}, with \(E=\Omega\).
By \eqref{eq:approx}, \(\left|\Omega_j\right|=\left|\Omega\right|\)
and the Gram matrices of \(Z\) on \(\Omega_j\) tend to \(I_N\).
Thus, for \(j\) large enough, we can orthonormalize \(Z\) on
\(\Omega_j\), obtaining \(U_j=P_jZ\) with \(P_j\to I_N\) and
\(\left(U_j\right)_1\ge0\). The products of the functions \(Z_k\)
and the products of their first derivatives are continuous with
compact support. Hence \eqref{eq:approx} also gives convergence
of \(q_{\Omega_j,a}\left(Z_k,Z_\ell\right)\) to
\(q_{\Omega,a}\left(Z_k,Z_\ell\right)\) for every \(k,\ell\).
Since \(P_j\to I_N\), it follows that
\[
 Q_{\Omega_j}\left(U_j\right)\longrightarrow Q_\Omega\left(Z\right).
\]
To deal with the direction energy, take a subsequence realizing
\(\liminf_j A_{\Omega_j}\left(U_j\right)\). Passing to a further
subsequence, we may suppose that \(\mathbf1_{\Omega_j}\to\mathbf1_\Omega\)
almost everywhere. At almost every \(x\in\Omega\) these characteristic
functions are eventually equal to one, and we can use the lower
semicontinuity of \(\Psi\) since \(P_jZ\to Z\) and
\(P_j\nabla Z\to\nabla Z\) pointwise. Outside \(\Omega\) we need only
the nonnegativity of \(\Psi\). Fatou's lemma yields
\[
 A_\Omega\left(Z\right)\le\liminf_j\int_{\mathbb R^d}
 \mathbf1_{\Omega_j}\Psi\left(P_jZ,P_j\nabla Z\right)\,\mathrm{d}x
 =\liminf_j A_{\Omega_j}\left(U_j\right).
\]
We can therefore pass to the limit in \eqref{eq:strong} for \(U_j\)
on \(\Omega_j\) and obtain the inequality for \(Z\) on \(\Omega\).

Finally, by Lemma~\ref{lem:compact}, we may approximate each component
of \(U\) in the form norm by smooth functions of compact support,
choosing the first one nonnegative on all of \(\mathbb R^d\).
Orthonormalization on \(\Omega\) preserves this property and does not
affect convergence, since the corresponding matrices tend to \(I_N\).
The result now follows from the preceding case, the continuity of
\(Q_\Omega\) in the form norm and \eqref{eq:lsc}.
\end{proof}

\section{The eigenvalue bound and equality}\label{sec:end}

We can now apply the argument following \eqref{eq:strong}. Taking
\(N=2\) on every bounded Lipschitz open set gives
\(\delta\le\delta/2\), whence \(\delta=0\). We return to \(N=n\).
The term involving the direction energy will be essential in the
discussion of equality.

\begin{proof}[Proof of Theorem~\ref{thm:main}]
With the normalization \eqref{eq:normal}, we have
\(\left|\Omega\right|=n\omega_d\). Choose a nonnegative normalized
first eigenfunction \(u_1\) and complete it to an orthonormal family
\(U\) of eigenfunctions corresponding to the first \(n\) eigenvalues.
Since \(T=1\) and \(\delta=0\), Proposition~\ref{prop:form} gives
\[
 n\lambda_n\left(\Omega,a\right)
 \ge\sum_{i=1}^n\lambda_i\left(\Omega,a\right)
 =Q_\Omega\left(U\right)\ge nh\left(a\right)+\gamma A_\Omega\left(U\right).
\]
This proves the inequalities. Suppose now that either the mean of the
first \(n\) eigenvalues or the \(n\)th eigenvalue itself is equal to
\(h\left(a\right)\). In both cases the sum is \(nh\left(a\right)\).
Since \(\gamma>0\), we have \(A_\Omega\left(U\right)=0\) for
\emph{every} such choice of \(U\). We shall make use of this freedom
to choose the eigenfunctions according to the connected components
of \(\Omega\).

\smallskip
\emph{Step 1. Choice of the eigenfunctions.}
By the local graph condition, each point of \(\partial\Omega\)
has a neighborhood whose intersection with \(\Omega\) is connected.
Consequently it belongs to the boundary of exactly one component,
and each component has locally Lipschitz boundary. There are at most
countably many components, since each contains a point with rational
coordinates.

The squared \(L^2\) norm and the two integrals in the Robin form
are sums of the corresponding quantities on the components.
Conversely, a family of functions on the components whose squared
form norms have finite sum defines a function in
\(\mathcal V\left(\Omega\right)\). Indeed, weak derivatives can be
computed on each component separately, and the same holds for the
traces by the preceding observation on boundary points. Thus the
Robin operator is the orthogonal direct sum of the operators on the
components. We obtain an orthonormal basis of eigenfunctions by
extending the eigenfunctions of each component by zero to the rest
of \(\Omega\).

On each connected component the first eigenvalue is simple and the
corresponding eigenfunction can be chosen positive. To see this,
observe that the absolute value of a first eigenfunction still
minimizes the Rayleigh quotient. It therefore satisfies the weak
equation and is strictly positive in the interior by elliptic
regularity and the strong minimum principle \cite{GT}. If the first
eigenspace had dimension greater than one, a nontrivial linear
combination of two independent first eigenfunctions would vanish
at a prescribed interior point, contradicting this property.

Order the eigenvalues in nondecreasing order, with multiplicities,
and arrange the basis accordingly. On each component take the
positive first eigenfunction. Take the first \(n\) members of
this basis. If the \(n\)th eigenvalue is multiple, we take as many
basis elements in its eigenspace as are needed to complete the
family. Whenever a component contributes an eigenfunction to this
family, it also contributes its first eigenfunction, since every
higher eigenvalue of that component is strictly larger than its first.

\smallskip
\emph{Step 2. The \(n\) eigenfunctions come from distinct components.}
Consider a component contributing to the family \(U\) chosen in
Step~1. Its positive first eigenfunction occurs in \(U\), so \(w>0\)
throughout this component. By interior regularity, \(\xi\) is smooth
there. In view of \eqref{eq:A} and \(A_\Omega\left(U\right)=0\),
we have \(w^2\left|\nabla\xi\right|^2=0\) everywhere on the component.
It follows by connectedness that \(\xi\) is constant. Two members of
the family coming from this component would therefore be nonzero
constant multiples of \(w\) there and would both vanish elsewhere,
contrary to orthogonality. We have thus found \(n\) distinct
components \(O_1,\ldots,O_n\), each contributing its first eigenvalue.

\smallskip
\emph{Step 3. These components exhaust \(\Omega\) and are equal balls.}
Put \(v_i=\left|O_i\right|/\omega_d\). At this stage we know only that
\(v_i>0\) and \(\sum_{i=1}^n v_i\le n\). By \eqref{eq:twobounds}
and Jensen's inequality,
\begin{align*}
 nh\left(a\right)=\sum_{i=1}^n\lambda_1\left(O_i,a\right)
 &\ge \sum_{i=1}^n \lambda_1\left(B_{v_i^{1/d}},a\right)
 \ge nh\left(a\right)-aK\sum_{i=1}^n\log v_i\\
 &\ge nh\left(a\right)-naK\log\left(\frac1n\sum_{i=1}^n v_i\right)
 \ge nh\left(a\right).
\end{align*}
All the inequalities are therefore equalities. Since \(aK>0\),
equality in the last one implies \(\sum_i v_i=n\). Hence there are no
other components, as any nonempty open set has positive volume.
Equality in Jensen's inequality and the strict concavity of the
logarithm now give \(v_i=1\) for all \(i\). Finally, equality must
hold in each of the \(n\) first eigenvalue comparisons. It follows
from the discussion after \eqref{eq:quantform} that each \(O_i\) is a
unit ball. Their closures are pairwise disjoint, since a point of
contact would belong to the boundaries of two distinct components.

Conversely, for the union of \(n\) unit balls with pairwise disjoint
closures, the first \(n\) eigenvalues are all equal to \(h\left(a\right)\).
To return to the original volume, recall from \eqref{eq:scale} that
\(\lambda_j\left(r^{-1}\Omega,\alpha r\right)=r^2\lambda_j\left(\Omega,\alpha\right)\)
and \(h\left(\alpha r\right)=r^2\lambda_1\left(B_r,\alpha\right)\).
This proves \eqref{eq:result} and the assertions concerning equality.
\end{proof}

The restriction on the parameter comes from the final estimate. In
Section~\ref{sec:assembly} the Gaussian cut gives rise to the term
\(\left(H+1/H\right)F\), and averaging over the angular radii gives
\(2F'\). Since \(F\le\sqrt{FW}\) and \(2F'\le30\sqrt{FW}\), their sum
is at most \(\left(H+31\right)\sqrt{FW}\). Completing the square leaves
\(\left[1-a\left(H+31\right)^2\right]Wz^2\).
Since \(W\ge1/8\), taking \(a\le\left(H+32\right)^{-2}\) retains a
strictly positive multiple of the direction energy even at the
endpoint. This sufficient condition need not be optimal.

One cannot, however, expect the conclusion to hold for all
\(\alpha>0\) in general. Denote the Dirichlet eigenvalues by
\(\lambda_j^D\). In dimension two, for each \(n\ge3\), Kennedy
\cite[Lemma~3.3]{KennedyHigher} gives a bounded Lipschitz open set
\(E\) of area \(c\) for which
\[
 \lambda_n\left(E,\alpha\right)\le\lambda_n^D\left(E\right)
 <\lambda_1^D\left(B_r\right)
 =\lim_{\beta\to\infty}\lambda_1\left(B_r,\beta\right).
\]
For the first inequality and the limit, see
\cite[Lemma~A.1(ii),(iii)]{KennedyHigher}. Thus
\(\lambda_n\left(E,\alpha\right)<\lambda_1\left(B_r,\alpha\right)\)
for all sufficiently large \(\alpha\).

\paragraph*{Declaration of AI-assisted writing.}
The authors acknowledge the use of ChatGPT (GPT-6 Astra Pro) for
grammar checking and language polishing, as well
as for assistance with lengthy but elementary calculations. In
particular, AI tools assisted with the Gaussian tail comparisons for
correlated directions, the expectation estimates used to control the
mass of the selected sets, and the coarea and angular-averaging
estimates for the common interfaces in Section~\ref{sec:partition}.
They also assisted with checking the one-dimensional polynomial
inequality used to choose the averaging distribution and the explicit
constants in the final estimate. The authors checked the AI-assisted
arguments and computations and take full responsibility for the
contents of the paper.

\paragraph*{Data availability.}
No datasets were generated or analysed during this study.

\paragraph*{Competing interests.}
The authors declare that they have no competing interests.


\begin{thebibliography}{99}

    \bibitem{AFP}
        L. Ambrosio, N. Fusco and D. Pallara,
        \emph{Functions of bounded variation and free discontinuity problems},
        Oxford Mathematical Monographs, Clarendon Press, Oxford, 2000.

    \bibitem{AFK}
        P. R. S. Antunes, P. Freitas and J. B. Kennedy,
        Asymptotic behaviour and numerical approximation of optimal eigenvalues
        of the Robin Laplacian, \emph{ESAIM Control Optim. Calc. Var.}
        \textbf{19} (2013), 438--459.

    \bibitem{AW}
        W. Arendt and M. Warma,
        The Laplacian with Robin boundary conditions on arbitrary domains,
        \emph{Potential Anal.} \textbf{19} (2003), 341--363.

    \bibitem{Bossel}
        M.-H. Bossel, Membranes \'elastiquement li\'ees: extension du
        th\'eor\`eme de Rayleigh--Faber--Krahn et de l'in\'egalit\'e de Cheeger,
        \emph{C. R. Acad. Sci. Paris S\'er. I Math.} \textbf{302} (1986), 47--50.

    \bibitem{BFNT}
        D. Bucur, V. Ferone, C. Nitsch and C. Trombetti,
        The quantitative Faber--Krahn inequality for the Robin Laplacian,
        \emph{J. Differential Equations} \textbf{264} (2018), 4488--4503.

    \bibitem{BFK}
        D. Bucur, P. Freitas and J. Kennedy,
        The Robin problem, in A. Henrot (ed.), \emph{Shape optimization and
        spectral theory}, De Gruyter Open, 2017, 78--119.

    \bibitem{BG}
        D. Bucur and A. Giacomini,
        Minimization of the \(k\)-th eigenvalue of the Robin Laplacian,
        \emph{J. Funct. Anal.} \textbf{277} (2019), 643--687.

    \bibitem{BucurHenrot}
        D. Bucur and A. Henrot,
        Maximization of the second non-trivial Neumann eigenvalue,
        \emph{Acta Math.} \textbf{222} (2019), no.~2, 337--361.

    \bibitem{CH}
        R. Courant and D. Hilbert,
        \emph{Methods of mathematical physics}, Vol.~I,
        Interscience, New York, 1953.

    \bibitem{Daners}
        D. Daners, A Faber--Krahn inequality for Robin problems in any space
        dimension, \emph{Math. Ann.} \textbf{335} (2006), 767--785.

    \bibitem{DK}
        D. Daners and J. B. Kennedy,
        Uniqueness in the Faber--Krahn inequality for Robin problems,
        \emph{SIAM J. Math. Anal.} \textbf{39} (2007), 1191--1207.

    \bibitem{Davies}
        E. B. Davies, \emph{Spectral theory and differential operators},
        Cambridge Studies in Advanced Mathematics 42,
        Cambridge University Press, Cambridge, 1995.

    \bibitem{EG}
        L. C. Evans and R. F. Gariepy,
        \emph{Measure theory and fine properties of functions}, revised edition,
        CRC Press, Boca Raton, 2015.

    \bibitem{Faber}
        G. Faber, Beweis, da\ss\ unter allen homogenen Membranen von gleicher
        Fl\"ache und gleicher Spannung die kreisf\"ormige den tiefsten Grundton
        gibt, \emph{Sitzungsber. Bayer. Akad. Wiss. M\"unchen Math.-Phys. Kl.}
        (1923), 169--172.

    \bibitem{FK}
        P. Freitas and J. Kennedy,
        Extremal domains and P\'olya-type inequalities for the Robin Laplacian
        on rectangles and unions of rectangles, \emph{Int. Math. Res. Not. IMRN}
        \textbf{2021} (2021), no.~18, 13730--13782.

    \bibitem{GT}
        D. Gilbarg and N. S. Trudinger,
        \emph{Elliptic partial differential equations of second order},
        Classics in Mathematics, Springer, Berlin, 2001.

    \bibitem{Henrot}
        A. Henrot, \emph{Extremum problems for eigenvalues of elliptic operators},
        Frontiers in Mathematics, Birkh\"auser, Basel, 2006.

    \bibitem{HJ}
        R. A. Horn and C. R. Johnson, \emph{Matrix analysis},
        second edition, Cambridge University Press, Cambridge, 2013.

    \bibitem{KennedySecond}
        J. B. Kennedy, An isoperimetric inequality for the second eigenvalue of
        the Laplacian with Robin boundary conditions,
        \emph{Proc. Amer. Math. Soc.} \textbf{137} (2009), 627--633.

    \bibitem{KennedyHigher}
        J. B. Kennedy, On the isoperimetric problem for the higher eigenvalues
        of the Robin and Wentzell Laplacians,
        \emph{Z. Angew. Math. Phys.} \textbf{61} (2010), 781--792.

    \bibitem{Krahn}
        E. Krahn, \"Uber eine von Rayleigh formulierte Minimaleigenschaft
        des Kreises, \emph{Math. Ann.} \textbf{94} (1925), 97--100.

    \bibitem{Krahn1926}
        E. Krahn, \"Uber Minimaleigenschaften der Kugel in drei und mehr
        Dimensionen, \emph{Acta Comment. Univ. Tartu (Dorpat) A}
        \textbf{9} (1926), no.~1, 1--44.

    \bibitem{LOT}
        J. R. Lee, S. Oveis Gharan and L. Trevisan,
        Multiway spectral partitioning and higher-order Cheeger inequalities,
        \emph{J. ACM} \textbf{61} (2014), no.~6, Article 37, 30 pp.

    \bibitem{Maggi}
        F. Maggi, \emph{Sets of finite perimeter and geometric variational
        problems: an introduction to geometric measure theory},
        Cambridge Studies in Advanced Mathematics 135, Cambridge University
        Press, Cambridge, 2012.

    \bibitem{McLean}
        W. McLean, \emph{Strongly elliptic systems and boundary integral
        equations}, Cambridge University Press, Cambridge, 2000.

    \bibitem{Rayleigh}
        Lord Rayleigh, \emph{The theory of sound}, 2nd ed., vol.~1,
        Macmillan, London, 1894.

    \bibitem{Sard}
        A. Sard, The measure of the critical values of differentiable maps,
        \emph{Bull. Amer. Math. Soc.} \textbf{48} (1942), 883--890.

\end{thebibliography}
\end{document}